\documentclass[10pt]{amsart}
\usepackage[margin=1.5in]{geometry}
\usepackage{lmodern}
\usepackage{lmodern}
\usepackage[T1]{fontenc}
\usepackage[utf8]{inputenc}
\usepackage{xcolor}
\usepackage{amstext}
\usepackage{amsthm}
\usepackage{amssymb}
\usepackage{stmaryrd}
\usepackage{geometry}
\usepackage{microtype}
\usepackage[bookmarks=false,
 breaklinks=false,pdfborder={0 0 1},backref=false,colorlinks=true]
 {hyperref}
\hypersetup{pdftitle={Upper intermediate Ricci curvature and vanishing of Betti numbers},
 pdfauthor={Xiaolong Li, Elham Matinpour, Peter Petersen},
 linkcolor=blue,citecolor=blue,urlcolor=blue}

\makeatletter
\numberwithin{equation}{section}
\numberwithin{figure}{section}

\@ifundefined{date}{}{\date{}}
\usepackage{amsthm}

\numberwithin{equation}{section}
\newtheorem{theorem}{Theorem}[section]
\newtheorem{proposition}[theorem]{Proposition}\newtheorem{lemma}[theorem]{Lemma}\newtheorem{corollary}[theorem]{Corollary}\theoremstyle{remark}
\newtheorem{example}[theorem]{Example}\newcommand{\Scal}{\operatorname{Scal}}
\newcommand{\spann}{\operatorname{span}}
\newcommand{\Ric}{\operatorname{Ric}}
\newcommand{\tr}{\operatorname{tr}}
\newcommand{\Id}{\operatorname{Id}}
\newcommand{\CP}{\mathbb{CP}}
\newcommand{\R}{\mathbb{R}}
\title[Upper intermediate Ricci curvature]{Upper intermediate Ricci curvature and vanishing of Betti numbers}
\author{Xiaolong Li}
\address{Department of Mathematics and Statistics, Auburn University,
Auburn, AL 36849, USA}
\email{xil0005@auburn.edu}
\thanks{Xiaolong Li was supported in part by the National Science
Foundation (DMS-2553660) and Auburn University start-up funding.}
\author{Elham Matinpour}
\address{Department of Mathematics and Statistics, Auburn University,
Auburn, AL 36849, USA}
\email{elm0135@auburn.edu}
\author{Peter Petersen}
\address{University of California, Los Angeles, 520 Portola Plaza,
Los Angeles, CA 90095, USA}
\email{petersen@math.ucla.edu}


\makeatother

\providecommand\theoremname{Theorem}
\theoremstyle{plain}

\begin{document}
\begin{abstract}
We prove a sharp vanishing and rigidity theorem for closed Riemannian
manifolds of dimension $n\geq5$ under the upper intermediate Ricci
bound $\frac{1}{2}\Ric^{2}\leq\Scal/((n-1)(n-2))$. Every harmonic
form of degree $1,...,n-1$ is parallel. If the metric is nonflat,
the universal Riemannian cover is either a compact rational homology
sphere or isometric to $\R\times S^{n-1}(c)$. If the inequality is
strict at one point, then the Betti numbers vanish. The corresponding
sectional curvature bound has the same optimal factor. In dimension
4, the bound $\Ric^{2}\leq\frac{5}{24}\Scal$ classifies closed not
flat manifolds as $S^{4}$ or $\mathbb{RP}^{4}$ up to diffeomorphism,
or up to a factor as $\CP^{2}$ with the Fubini--Study metric. We
also give upper bounds for $\Ric^{p}$ that make harmonic forms parallel
in prescribed degrees, with projective rigidity when the metric is
nonflat and a Betti number in those degrees is nonzero. The optimal
coefficients for vanishing in degrees $p\leq j\leq n-p$ are asymptotic
to $p/n^{2}$. For Einstein metrics, a simpler bound yields parallel
forms in degrees $1,...,p+1$. The proofs use estimates for the Weitzenböck
curvature term obtained by averaging over orthonormal frames. 
\end{abstract}

\maketitle

\section{Introduction}

Yau's pinching problem asks whether a lower bound for sectional curvature
in terms of scalar curvature forces a closed simply connected manifold
to be a sphere. In the formulation of \cite[Problem~12, p.~4]{Yau},
\cite[p.~369]{SY}, and \cite[p.~525]{GX}, the question is whether
\begin{equation}
\sec>\frac{\Scal}{n(n+2)}\label{eq:yau-pinching}
\end{equation}
on a closed simply connected Riemannian $n$-manifold, $n\geq4$,
implies that the manifold is homeomorphic to $S^{n}$. We study the
corresponding question for upper curvature bounds: how small must
sectional curvature, or a sum of sectional curvatures, be relative
to scalar curvature to force the vanishing of Betti numbers?

For $1\leq p\leq n-1$, the \emph{upper $p$th intermediate Ricci
curvature} is 
\[
\Ric^{p}(R)=\max_{v,e_{1},\ldots,e_{p}}\sum^{p}_{i=1}R(v,e_{i},v,e_{i}),
\]
where the maximum is over orthonormal $(p+1)$-frames in one tangent
space. Thus $\Ric^{1}=\max\sec$, and $\Ric^{2}$ is the largest sum
of two sectional curvatures determined by an orthonormal triple. All
curvature bounds in this paper are pointwise. A strict upper bound
at a point means that the strict inequality holds for every relevant
frame there. We write $b_{j}(M)=\dim H^{j}(M;\R)$, and all manifolds
are connected.

Our first result offers a sharp bound.

\begin{theorem}\label{thm:upper-homology} Let $(M^{n},g)$ be a
closed connected Riemannian manifold, $n\geq5$. If 
\begin{equation}
\frac{1}{2}\Ric^{2}(R)\leq\frac{\Scal}{(n-1)(n-2)},\label{eq:upper-pinching}
\end{equation}
then every harmonic $j$-form is parallel for $1\leq j\leq n-1$.
Moreover, 
\begin{enumerate}
\item \label{it:upper-strict} If \eqref{eq:upper-pinching} is strict at
some point, then 
\[
b_{j}(M)=0\qquad\text{for }1\leq j\leq n-1,
\]
and the universal cover of $M$ is a compact rational homology sphere.
In this case $M$ itself is a rational homology sphere if $n$ is
odd or $M$ is orientable. 
\item \label{it:upper-endpoints} If $g$ is not flat and $b_{j}(M)>0$
for some $1\leq j\leq n-1$, then the universal Riemannian cover of
$M$ is isometric to $\R\times S^{n-1}(c)$ for some $c>0$, where
$S^{n-1}(c)$ is the round sphere of sectional curvature $c$. 
\item \label{it:upper-infinite} Suppose $g$ is not flat. If $\pi_{1}(M)$
is infinite, then it is virtually cyclic and the universal Riemannian
cover is isometric to $\R\times S^{n-1}(c)$ for some $c>0$. If $\pi_{1}(M)$
is finite, the universal cover is a compact rational homology sphere.
In this case, if $n$ is even, $\pi_{1}(M)$ is trivial when $M$
is orientable and has order two otherwise. 
\end{enumerate}
\end{theorem}

Since $\frac{1}{2}\Ric^{2}\leq\max\sec$, this immediately gives a
sharp sectional curvature bound.

\begin{corollary}\label{cor:upper-sectional} Let $(M^{n},g)$ be
a closed connected Riemannian manifold, $n\geq5$. If 
\[
\sec\leq\frac{\Scal}{(n-1)(n-2)}
\]
at every point, then all conclusions of Theorem~\ref{thm:upper-homology}
hold, with the sectional bound above in place of \eqref{eq:upper-pinching}.
In particular, if the sectional bound is strict on every two-plane
at one point, then the Betti numbers vanish and the universal cover
is a compact rational homology sphere. The pinching coefficient is
optimal. \end{corollary}

The product $S^{1}\times S^{n-1}(1)$ has 
\[
\max\sec=1,\qquad\Ric^{2}=2,\qquad\Scal=(n-1)(n-2),\qquad b_{1}=1.
\]
This yields equality for both bounds and shows that the coefficients
cannot be increased in the vanishing statements. Note also that flat
tori satisfy both weak bounds. No orientability assumption is needed
for the vanishing of Betti numbers. The qualification in the rational
homology sphere conclusion concerns only top-degree cohomology; see
Section~\ref{sec:prelim}.

\subsection*{Lower bounds, Einstein metrics, and prescribed degrees}

Our companion paper \cite[Theorem~1.1]{LMPYau} proves that Yau's
strict lower bound \eqref{eq:yau-pinching} forces Betti numbers to
vanish. More generally, let $\Ric_{p}$ be defined by taking the minimum,
rather than the maximum, over the frames in the definition of $\Ric^{p}$.
For $1\leq p\leq n/2$, the bound 
\begin{equation}
\frac{\Ric_{p}(R)}{p}\geq\frac{\Scal}{n(n+2)}\label{eq:lower-intermediate-pinching}
\end{equation}
makes harmonic forms parallel in degrees $p\leq j\leq n-p$, and strict
inequality at one point forces vanishing \cite[Theorem~1.2]{LMPYau}.
For $p=2$, the strict conclusion holds in degrees $1,...,n-1$. Under
the weak bound for $p=2$, all intermediate Betti numbers vanish for
a nonflat metric unless the manifold is a quotient of complex projective
space with a scaled Fubini--Study metric \cite[Corollary~1.3 and Theorem~1.5]{LMPYau}.
Theorem~\ref{thm:upper-homology} gives the corresponding result
for an upper bound, with the round cylinder as the exceptional universal
cover.

Upper and lower intermediate Ricci bounds are particularly closely
related for Einstein metrics. In that case a simple upper bound makes
harmonic forms parallel in a range beginning with degree 1.

\begin{theorem}\label{thm:upper-einstein} Let $(M^{n},g)$ be a
closed connected Einstein manifold, $n\geq4$, and fix an integer
$1\leq p\leq n/2$. If 
\begin{equation}
\Ric^{p}(R)\leq\frac{p+3}{n(n+2)}\Scal,\label{eq:projective-upper}
\end{equation}
then every harmonic $j$-form is parallel for $1\leq\min\{j,n-j\}\leq p+1$.
Moreover, 
\begin{enumerate}
\item If \eqref{eq:projective-upper} is strict at some point, then $b_{j}(M)=0$
for every $j$ in this range. 
\item If $g$ is not flat and $b_{j}(M)>0$ for some $j$ with $1\leq\min\{j,n-j\}\leq p$,
then $n$ and $j$ are even, and the universal Riemannian cover is
isometric to a constant multiple of $\CP^{n/2}$ with the Fubini--Study
metric. 
\end{enumerate}
\end{theorem}

The conclusions that forms are parallel or vanish hold in degrees
$1,...,n-1$ provided $n\leq2p+3$. This range cannot be improved
in general: the homogeneous nearly Kähler metric on $S^{3}\times S^{3}$
satisfies \eqref{eq:projective-upper} strictly for $p=1$, but has
$b_{3}=2$ and no nonzero parallel 3-form (Example~\ref{ex:nearly-kahler}).
The Einstein assumption is also necessary. For example, $S^{3}(3/2)\times S^{10}(1)$
satisfies the same strict bound for $p=3$ and has $b_{3}=1$ (Example~\ref{ex:sphere-products}).

On an Einstein manifold, each \emph{Jacobi operator} $e\mapsto R(v,e)v$
has trace $\Scal/n$, so complementary Jacobi sums imply 
\[
\Ric^{p}+\Ric_{n-1-p}=\frac{\Scal}{n}.
\]
Thus \eqref{eq:projective-upper} is equivalent to $\Ric_{n-1-p}/(n-1-p)\geq\Scal/(n(n+2))$
and becomes stronger as $p$ increases. The Fubini--Study metric
on $\CP^{n/2}$, normalized to have holomorphic sectional curvature
4, has $\Ric^{p}=p+3$ and $\Scal=n(n+2)$. A power of its Kähler
form gives a nonzero class in the even degree in $\{p,p+1\}$. Consequently
the coefficient in Theorem~\ref{thm:upper-einstein} is sharp for
its vanishing conclusion in every even dimension.

For general metrics, a stronger upper bound implies vanishing in the
central range of degrees. We denote the coefficient by $B_{n,p}$;
the explicit formula is given in \eqref{eq:prescribed-coefficient}
in Section~\ref{sec:prescribed-vanishing}.

\begin{theorem}\label{thm:upper-prescribed} Let $(M^{n},g)$ be
a closed connected Riemannian manifold, $n\geq4$, and fix an integer
$1\leq p\leq n/2$. If 
\begin{equation}
\Ric^{p}(R)\leq B_{n,p}\Scal\label{eq:prescribed-pinching}
\end{equation}
at every point, then every harmonic $j$-form is parallel for $p\leq j\leq n-p$.
Moreover, 
\begin{enumerate}
\item If \eqref{eq:prescribed-pinching} is strict at some point, then $b_{j}(M)=0$
for every $p\leq j\leq n-p$. 
\item If $g$ is not flat, then all Betti numbers in this range vanish unless
$n=2p$, $p$ is even, and $(M,g)$ is isometric to $\CP^{p}$ with
a constant multiple of the Fubini--Study metric. 
\end{enumerate}
\end{theorem}

In the exceptional case, the range consists of the single middle degree
$j=p=n/2$, and $b_{p}=1$. In particular, for $p=2$, a nonflat metric
satisfying \eqref{eq:prescribed-pinching} with $b_{2}>0$ must have
$n=4$ the metric is a multiple of the Fubini-Study metric on $\CP^{2}$.
The coefficients $B_{n,p}$ agree with the Einstein coefficient when
$n=2p$ or $n=2p+1$. They are asymptotically optimal: both $B_{n,p}$
and the optimal vanishing coefficients have leading term $p/n^{2}$,
uniformly for $1\leq p\leq n/2$ as $n\to\infty$ (Proposition~\ref{prop:optimal-asymptotic}).
Exact optimality of $B_{n,p}$ is not asserted for every pair $(n,p)$.

A bound on the second intermediate Ricci curvature can also be adapted
to a chosen pair of complementary degrees. This gives larger coefficients
than the all-degree bound \eqref{eq:upper-pinching}. Let $A_{n,p}$
be the explicit positive constants listed in \eqref{eq:second-degree-coefficients}
in Section~\ref{sec:upper}.

\begin{theorem}\label{thm:second-prescribed-range} Let $(M^{n},g)$
be a closed connected Riemannian manifold, $n\geq5$, and fix an integer
$2\leq p\leq n/2$. If 
\[
\Ric^{2}(R)\leq A_{n,p}\Scal
\]
at every point, then every harmonic form of degree $p$ or $n-p$
is parallel. If the inequality is strict at some point, then $b_{p}(M)=b_{n-p}(M)=0$.
\end{theorem}

For example, $A_{5,2}=13/76$ and $A_{6,2}=A_{6,3}=5/48$. The coefficient
$A_{6,2}$ is sharp for cohomology vanishing, as shown by $\CP^{3}$.
Several other coefficients are sharp for the underlying algebraic
curvature estimates; those assertions are specified in Sections~\ref{sec:two-forms}
and~\ref{sec:upper}. Taking the minimum of $A_{n,j}$ over $p\leq j\leq\lfloor n/2\rfloor$
gives a bound for the entire range $p\leq j\leq n-p$. For $n\geq8$,
this minimum is $A_{n,\max\{p,4\}}$. Proposition~\ref{prop:intermediate-harmonic-pinching}
gives a single formula for the range $2\leq j\leq n-2$.

\subsection*{Dimension four}

The dimension restriction in Theorem~\ref{thm:upper-homology} is
necessary. On $\CP^{2}$ with holomorphic sectional curvature 4, the
eigenvalues of the Jacobi operator are $4,1,1$. Hence $\Ric^{2}=5$,
$\Scal=24$, and $b_{2}=1$, although the 4-dimensional version of
\eqref{eq:upper-pinching} holds with strict inequality. The appropriate
bound in dimension 4 gives a diffeomorphism classification and a projective
rigidity alternative.

\begin{theorem}\label{thm:four-classification} Let $(M^{4},g)$
be a closed connected nonflat Riemannian 4-manifold. If 
\begin{equation}
\frac{1}{2}\Ric^{2}(R)\leq\frac{5}{48}\Scal\label{eq:upper-four-ricci}
\end{equation}
at every point, then $M$ is diffeomorphic to $S^{4}$ or $\mathbb{RP}^{4}$,
or $(M,g)$ is isometric to $\CP^{2}$ with a constant multiple of
the Fubini--Study metric. If \eqref{eq:upper-four-ricci} is strict
at some point, then $M$ is diffeomorphic to $S^{4}$ or $\mathbb{RP}^{4}$.
\end{theorem}

The Fubini--Study metric attains equality and proves sharpness for
the spherical space form conclusion under strict pinching. Gu and
Xu \cite[Theorem~2(i)]{GX} obtained the spherical space form conclusion
under $\Ric^{2}<5\Scal/27$ everywhere; the coefficient here is $5/24$.
The proof first derives 
\begin{equation}
\max\sec\leq\frac{\Scal}{6}\label{eq:upper-four-pinching}
\end{equation}
from \eqref{eq:upper-four-ricci}, and then uses the 4-dimensional
biorthogonal curvature classification. Costa and Ribeiro \cite[Theorem~1]{CR}
proved that classification for closed oriented manifolds with positive
scalar curvature. Cao and Li \cite[Theorem~1.3]{CaoLiFour} included
the cases in which scalar curvature vanishes. Section~\ref{sec:four-classification}
explains why the universal cover is compact and how the classification
descends to $M$.

\subsection*{Related pinching results}

Yau's sphere conclusion is known for Einstein metrics \cite[Corollary~3.1]{XG}
and in dimension 4 \cite[Corollary~1]{CR}. In general dimensions,
sphere theorems under stronger lower sectional bounds were established
in \cite{GX,Li,Ge}. For odd $n\geq7$, Zhang \cite[Corollary~1.7]{Zhang}
obtained cohomology vanishing for nonflat metrics with a smaller coefficient
than the one in \eqref{eq:yau-pinching}.

For upper sectional bounds in dimension $n\geq4$, Gu and Xu \cite[Theorem~1(i)]{GX}
proved a diffeomorphic spherical space form theorem using $\sec<5\Scal/(5n(n-1)-12)$;
see also \cite{XGRicci} for a related Ricci curvature condition.
Cui and Sun \cite[Remarks~1.1 and~3.1]{CS} obtained positive isotropic
curvature assuming $\sec<\Scal/(n(n-1)-6)$ and noted an independent
proof by Gu, Xu, and Zhao. For $n\geq6$, Li \cite[Theorem~1.5]{Li}
proved that the universal cover is homeomorphic to $S^{n}$ if the
fundamental group is finite and the average of the sectional curvatures
of any two orthogonal planes satisfies the same upper bound. Corollary~\ref{cor:upper-sectional}
offers a weaker bound for cohomology vanishing without a fundamental-group
assumption. Gu and Xu also proposed stronger upper pinching conjectures.
Section~\ref{sec:curvature-examples} records their precise formulations
and the counterexamples given by various products of circles and spheres.

In dimension 5, Berger \cite[corollary to Theorem~2]{Berger1960}
proved that strictly $2/11$-pinched positive sectional curvature
implies the rational homology of a sphere. Ni and Wilking \cite[Corollary~1.4]{NW}
obtained the same conclusion in positive sectional curvature when
the smallest Jacobi operator eigenvalue is at least $2/11$ times
the largest. Theorem~\ref{thm:upper-homology} instead bounds the
two largest Jacobi eigenvalues relative to scalar curvature. In dimension
6, Seaman \cite{SeamanSix} proved $b_{3}=0$ assuming $(4\sqrt{10}-4)/(4\sqrt{10}+23)<\sec\leq1$.
Theorem~\ref{thm:second-prescribed-range} gives a condition for
the same degree in terms of $\Ric^{2}$ and $\Scal$.

Several related results concern projective rigidity. Xu and Gu \cite[Theorem~1.1(i)]{XG}
proved that a closed Einstein $n$-manifold, $n\geq4$, with $\sec<\Scal/[n(n-11/5)]$
is isometric to a spherical space form. Seaman \cite[Theorem~0.3]{SeamanOrthogonal}
obtained complex projective space rigidity from $b_{2}>0$ on closed
orientable nonflat manifolds of dimension at least 5 under weak pointwise
quarter-pinching of the averages of sectional curvatures of orthogonal
planes. For closed oriented Einstein 4-manifolds, Gursky and LeBrun
\cite[Theorem~A]{GL} proved similar rigidity with $\sec\geq0$ and
a nonzero positive-definite intersection form; see also \cite{Yang,Costa,Wu,CTEinstein,CT}
for sectional pinching results in dimension 4.

Curvature operator conditions provide another source of vanishing
theorems. For $1\leq p\leq n/2$, Petersen and Wink \cite[Theorem~A]{PW}
proved that positivity of the sum of the $n-p$ smallest curvature
operator eigenvalues forces $b_{j}=0$ for $1\leq\min\{j,n-j\}\leq p$.
Wink \cite[Theorem~A]{WinkThorpe} enlarged the allowed number of
eigenvalues in the homology sphere theorem for $n\geq6$. For the
curvature operator of the second kind, Nienhaus, Petersen, and Wink
\cite[Theorem~A]{NPW} proved that a closed orientable $n$-manifold
with $(n+2)/2$-nonnegative curvature operator is flat or a rational
homology sphere. Li \cite[Theorem~1.6]{LiJLMS} obtained the same
conclusion for $n\geq5$ while allowing the corresponding spectral
average to be negative. The circle product is the limiting example
for that result as well as for Theorem~\ref{thm:upper-homology}.
In the Kähler setting, Petersen and Wink \cite[Theorem~A]{PWHodge}
and Wink \cite[Theorem~B]{WinkKahler} gave conditions on the Kähler
curvature operator under which a closed Kähler manifold has, respectively,
the rational or real cohomology ring of complex projective space.

\subsection*{Curvature estimates and the proofs}

The proofs use the curvature term $Q_{j}(R)$ in the Bochner--Weitzenböck
formula, normalized by $Q_{j}(I)=j(n-j)\Id$, where $I$ is the tensor
of constant sectional curvature one. Nonnegativity of $Q_{j}(R)$
makes harmonic $j$-forms parallel, and positivity at one point forces
their vanishing. For the main theorem, we prove the following estimate.

\begin{theorem}\label{thm:upper-curvature-term} Let $n\geq5$ and
$1\leq j\leq n-1$. If an algebraic curvature tensor $E$ on $\R^{n}$
satisfies $\Ric_{2}(E)\geq0$, then 
\begin{equation}
Q_{j}(E)\leq\frac{j(n-j)}{2(n-1)}\Scal(E)\Id.\label{eq:upper-sharp-all-degrees}
\end{equation}
If $E\ne0$ and $2\leq j\leq n-2$, this inequality is strict on every
nonzero $j$-form. Consequently, every algebraic curvature tensor
$R$ on $\R^{n}$ satisfies 
\begin{equation}
Q_{j}(R)\geq\frac{j(n-j)}{2(n-1)}\left(\Scal(R)-\frac{(n-1)(n-2)}{2}\Ric^{2}(R)\right)\Id.\label{eq:intro-upper-second}
\end{equation}
\end{theorem}

The last inequality follows by applying the first to $E=\frac{1}{2}\Ric^{2}(R)I-R$.
The inequalities leaves us with the cases of degrees 1 and $n-1$.
A nonzero parallel form in either degree, or an infinite fundamental
group, implies that the universal cover has a nontrivial Euclidean
factor. The pinching then forces the other factor to be a round sphere.

In greater generality, we apply the same substitution $E=\frac{1}{p}\Ric^{p}(R)I-R$
and average the Ricci tensors of $(j+1)$-dimensional subspaces. The
frame identity from \cite[Proposition~3.1]{LMPYau}, combined in complementary
degrees, eliminates the ambient Ricci tensor and bounds $Q_{j}(E)$
by scalar curvature. For Einstein metrics the Ricci term is already
scalar. Equality is treated using parallel forms, holonomy, and the
algebraic characterization of the Fubini--Study metric. The sharper
second intermediate Ricci estimates begin with 2-forms and then pass
to higher degrees by averaging over hyperplanes.

These averaging arguments are related to earlier integral formulas
of Berger \cite{Berger1966} and Gray \cite{Gray}. Sphere integral
formulas for Weitzenböck curvature terms on symmetric tensors appear
in \cite[proof of Proposition~6.6]{HMS}, \cite[Proposition~3.1]{BM},
and \cite[Proposition~2.1 and Section~2.3]{MSW}.

Section~\ref{sec:prelim} fixes conventions and recalls the averaging
identities. Section~\ref{sec:curvature-examples} gives the examples.
Sections~\ref{sec:complementary-jacobi}--\ref{sec:prescribed-vanishing}
prove the estimates for general intermediate Ricci curvature pinching,
the Einstein theorem, and the prescribed-degree theorem, including
asymptotic optimality. Sections~\ref{sec:two-forms} and~\ref{sec:upper}
establish the second intermediate Ricci estimates. The proofs of Theorem~\ref{thm:upper-homology}
and the 4-dimensional classification occupy Sections~\ref{sec:endpoints}
and~\ref{sec:four-classification}, respectively.

\medskip{}
\noindent\textbf{AI disclosure.} The authors used OpenAI's ChatGPT
as an assistive tool in the development of the paper. The authors
take full responsibility for all mathematical arguments.

\section{The Bochner formula and averaging identities}

\label{sec:prelim}

We use the conventions and averaging identities of our companion paper
\cite[Sections~2 and~3]{LMPYau}, recalling the facts needed below.

Let $R$ be an algebraic curvature tensor on a Euclidean space $(V,g)$
of dimension $n$. For an orthonormal pair $X,Y$ our convention is
$R(X,Y,X,Y)=\sec(X\wedge Y)$. Writing $R_{ijkl}=R(e_{i},e_{j},e_{k},e_{l})$
in an orthonormal frame, we have 
\[
\Ric(R)_{ij}=\sum_{a}R_{iaja}\quad\text{and}\quad\Scal(R)=2\sum_{i<j}R_{ijij}.
\]
Write $I$ for the tensor of constant sectional curvature 1. For a
unit vector $v$, the Jacobi operator $\mathcal{J}_{v}$ on $v^{\perp}$
is defined by $\langle\mathcal{J}_{v}w,z\rangle=R(v,w,v,z)$. When
acting on $V$, we extend $\mathcal{J}_{v}$ by zero on $\R v$. An
algebraic curvature tensor $E$ has nonnegative $p$th intermediate
Ricci curvature if every orthonormal $(p+1)$-frame $v,e_{1},\ldots,e_{p}$
satisfies 
\[
\sum^{p}_{i=1}E(v,e_{i},v,e_{i})\geq0.
\]
Thus $\Ric^{p}(R)\leq ph$ precisely when $hI-R$ has nonnegative
$p$th intermediate Ricci curvature.

The normalized intermediate Ricci curvatures satisfy 
\[
\min\sec=\Ric_{1}\leq\frac{\Ric_{2}}{2}\leq\cdots\leq\frac{\Ric_{n-1}}{n-1}
\]
and 
\[
\max\sec=\Ric^{1}\geq\frac{\Ric^{2}}{2}\geq\cdots\geq\frac{\Ric^{n-1}}{n-1}\geq\frac{\Scal}{n(n-1)}.
\]
The monotonicity inequalities follow by averaging over subframes.
The last inequality uses the fact that $\Ric^{n-1}$ is the largest
eigenvalue of the Ricci tensor. Thus an upper bound on $\Ric^{p}/p$
becomes weaker as $p$ increases and a lower bound on $\Ric_{p}/p$
also becomes weaker as $p$ increases.

Suppose $\Ric_{p}(E)\geq0$ and let $H\subset V$ be a subspace. If
$\dim H\geq p+1$, averaging the nonnegative $p$-term sums through
each unit vector in $H$ gives $\Ric(E|_{H})\geq0$. If $\Scal(E|_{H})=0$,
this Ricci tensor vanishes and every sum in each average is zero.
When $\dim H\geq p+2$, any two Jacobi eigenvalues through the same
vector can be compared by completing them with the same $p-1$ other
eigenvalues. They are therefore equal, and their $p$-term sums are
zero. Thus all sectional curvatures vanish and $E|_{H}=0$. For $p=2$
the same conclusion holds in dimension 3, where the Ricci tensor determines
the curvature tensor.

For a symmetric 2-tensor $L$, its Kulkarni--Nomizu product with
$g$ is 
\[
(L\owedge g)_{ijkl}=L_{ik}\delta_{jl}+L_{jl}\delta_{ik}-L_{il}\delta_{jk}-L_{jk}\delta_{il}.
\]
Thus $g\owedge g=2I$.

We identify $V$ with $V^{*}$ through $g$ and regard curvature tensors
as self-adjoint operators on $\Lambda^{2}V^{*}$, with $\langle R(e^{i}\wedge e^{j}),e^{k}\wedge e^{l}\rangle=R_{ijkl}$.
The inner product on curvature tensors is the Hilbert--Schmidt inner
product of these operators. In particular, 
\[
|R|^{2}=\frac{1}{4}\sum_{i,j,k,l}R^{2}_{ijkl}.
\]
We obtain the following inner products by contractions: 
\[
\langle R,L\owedge g\rangle=\langle\Ric(R),L\rangle\qquad\text{and}\qquad\langle R,I\rangle=\tfrac{1}{2}\Scal(R).
\]

\subsection{The Weitzenböck curvature term}

For an endomorphism $L$ of $V^{*}$, write $L^{[j]}$ for its action
by derivation on $j$-forms, given by 
\[
L^{[j]}(\alpha_{1}\wedge\cdots\wedge\alpha_{j})=\sum^{j}_{i=1}\alpha_{1}\wedge\cdots\wedge L\alpha_{i}\wedge\cdots\wedge\alpha_{j}.
\]
We identify $e_{a}\wedge e_{b}$ with the skew-adjoint endomorphism
$v\mapsto g(e_{a},v)e_{b}-g(e_{b},v)e_{a}$ and use the same notation
for its derivation action. The curvature term is 
\begin{equation}
Q_{j}(R)=-\sum_{a<b,\,c<d}R_{abcd}(e_{a}\wedge e_{b})\circ(e_{c}\wedge e_{d}).\label{eq:q-definition}
\end{equation}
The operator $Q_{j}(R)$ is self-adjoint, depends linearly on $R$,
and is independent of the chosen frame. With this convention the Bochner--Weitzenböck
formula reads $dd^{*}+d^{*}d=\nabla^{*}\nabla+Q_{j}(R)$ \cite[Theorem~9.4.1]{Petersen},
\cite[(2.2)]{BM}. Thus a harmonic $j$-form $\omega$ on a closed
manifold satisfies 
\begin{equation}
0=\int_{M}\bigl(|\nabla\omega|^{2}+\langle Q_{j}(R)\omega,\omega\rangle\bigr)\,dV.\label{eq:bochner}
\end{equation}
Here $dV$ is the Riemannian volume density. If $Q_{j}(R)\geq0$,
then $\omega$ is parallel. Positivity at one point makes $\omega$
vanish on its connected component.

For a symmetric endomorphism $L$ and either choice of orientation,
we recall from \cite[Lemma~2.1 and~(2.7)]{LMPYau} that 
\begin{align}
Q_{1}(R) & =\Ric(R),\nonumber \\
Q_{j}(I) & =j(n-j)\Id,\label{eq:q-constant}\\
*^{-1}Q_{n-j}(R)* & =Q_{j}(R),\label{eq:q-hodge}\\
Q_{j}(L\owedge g) & =(n-2j)L^{[j]}+j(\tr L)\Id,\nonumber \\
*^{-1}L^{[n-j]}* & =(\tr L)\Id-L^{[j]}.\label{eq:hodge-derivation}
\end{align}

For a closed nonorientable manifold we use Hodge duality on the orientation
double cover. Pullback to a finite Riemannian cover preserves harmonic
forms, and the transfer makes it injective on real cohomology. If
$M$ is closed and connected and $b_{1}=\cdots=b_{n-1}=0$, orientability
gives $b_{n}=1$. In odd dimensions the same equality follows from
$\chi(M)=0$, by Poincaré duality on the orientation cover and multiplicativity
of the Euler characteristic under finite covers. In both cases the
universal coefficient theorem implies that the manifold is a rational
homology sphere.

\subsection{Averages over spheres and frames}

We use the invariant probability measures $d\sigma$ on the unit sphere
and $d\mathcal{B}$ on the space of orthonormal frames, identified
with $\mathrm{O}(n)$. In dimension $d$, the second and fourth moments
are 
\[
\int_{S^{d-1}}u_{i}u_{j}\,d\sigma=\frac{1}{d}\delta_{ij}
\]
and 
\begin{equation}
\int_{S^{d-1}}u_{i}u_{j}u_{k}u_{l}\,d\sigma=\frac{1}{d(d+2)}\bigl(\delta_{ij}\delta_{kl}+\delta_{ik}\delta_{jl}+\delta_{il}\delta_{jk}\bigr).\label{eq:sphere-quartic}
\end{equation}
For a proof, see \cite[Lemma~2.2]{LMPYau}. For the Jacobi operator
of an algebraic curvature tensor $R$ this gives 
\[
\int_{S(V)}\tr(\mathcal{J}^{2}_{u})\,d\sigma(u)=\frac{1}{n(n+2)}\bigl(|\Ric(R)|^{2}+6|R|^{2}\bigr).
\]
The first two contractions in the fourth moment give $|\Ric(R)|^{2}$
and $4|R|^{2}$. For the third we use the Bianchi identity $R_{iajb}-R_{ibja}=R_{ijab}$
to obtain 
\[
\begin{aligned}4|R|^{2} & =\sum_{i,j,a,b}(R_{iajb}-R_{ibja})^{2}\\
 & =8|R|^{2}-2\sum_{i,j,a,b}R_{iajb}R_{ibja}.
\end{aligned}
\]
The third contraction therefore contributes $2|R|^{2}$.

Let $\operatorname{diag}_{\mathcal{B}}\Ric(R)$ denote the diagonal
part of the Ricci tensor in the frame $\mathcal{B}$. The same fourth
moment gives 
\begin{equation}
\begin{aligned}\int_{\mathrm{O}(n)}\operatorname{diag}_{\mathcal{B}}\Ric(R)\,d\mathcal{B} & =n\int_{S(V)}\Ric(R)(u,u)\,u\otimes u\,d\sigma(u)\\
 & =\frac{1}{n+2}\bigl(2\Ric(R)+\Scal(R)g\bigr).
\end{aligned}
\label{eq:diagonal-ricci-average}
\end{equation}

For an orthonormal frame $\mathcal{B}$ and $1\leq j\leq n-1$, sum
over its coordinate $(j+1)$-planes $H$, extending each $Q_{j}(R|_{H})$
by zero on the orthogonal complement of $\Lambda^{j}H^{*}$. Write
\[
B^{(j)}_{\mathcal{B}}(R)=\sum_{H}Q_{j}(R|_{H})\quad\text{and}\quad\overline{B}_{j}(R)=\int_{\mathrm{O}(n)}B^{(j)}_{\mathcal{B}}(R)\,d\mathcal{B}.
\]
The frame identity of \cite[Proposition~3.1]{LMPYau} gives 
\begin{equation}
(n+2)\overline{B}_{j}(R)=3Q_{j}(R)-j\Ric(R)^{[j]}+j\Scal(R)\Id.\label{eq:average}
\end{equation}
On each $H$, the Hodge star identifies $Q_{j}(R|_{H})$ with $\Ric(R|_{H})$.

For a Kähler algebraic curvature tensor $R$ on a Hermitian space
$(V,J)$ of real dimension $2r$, the holomorphic sectional curvature
has average 
\begin{equation}
\int_{S(V)}R(X,JX,X,JX)\,d\sigma(X)=\frac{1}{r(r+1)}\Scal(R).\label{eq:holomorphic-average}
\end{equation}
The three contractions in \eqref{eq:sphere-quartic} sum to $4\Scal(R)$
by the Kähler symmetries. See also \cite{Berger1966,Magnusson}.

\section{Examples}

\label{sec:curvature-examples}

We recall the two upper sectional pinching conjectures of Gu and Xu
\cite[pp.~525--526]{GX} before giving the relevant examples. First,
they conjectured that a closed Riemannian $n$-manifold, $n\geq4$,
satisfying 
\[
\frac{\Scal}{n(n-1)}>\frac{3}{5}\max\sec
\]
is diffeomorphic to a spherical space form. Second, for a closed simply
connected manifold of even dimension $n\geq4$, they conjectured that
the bounds 
\begin{equation}
\sec\leq1,\quad\Scal\geq\begin{cases}
\frac{n(n+2)}{4}, & \text{for }n=4\ \text{or }n\equiv2\pmod 4,\\
\frac{n(n+8)}{4}, & \text{for }n\equiv0\pmod 4,\ n\ne4,16,\\
144, & \text{for }n=16
\end{cases}\label{eq:gu-xu-even}
\end{equation}
imply that $M$ is diffeomorphic to $S^{n}$ or isometric to a compact
rank-one symmetric space. The three scalar curvature bounds in \eqref{eq:gu-xu-even}
are obtained by $\CP^{\frac{n}{2}}$, $\mathbb{H}P^{\frac{n}{4}}$,
and the Cayley plane, respectively, with their standard metrics scaled
to $\max\sec=1$ \cite[Example~1]{GX}. With this normalization, each
value is the largest scalar curvature among the nonspherical simply
connected compact rank-one symmetric spaces of that dimension. The
Cayley plane also gives the borderline value in the first conjecture.
The circle product $S^{1}\times S^{n-1}$ gives a counterexample to
the first conjecture for $n\geq6$. The simply connected product $S^{2}\times S^{n-2}$
gives counterexamples to the first conjecture for $n\geq9$ and to
the second for every even $n\geq6$ (Examples~\ref{ex:cylinder}
and~\ref{ex:sphere-products}).

For each unit vector $v$, the smallest and largest $p$-term Jacobi
sums are the sums of the $p$ smallest and the $p$ largest eigenvalues
of $\mathcal{J}_{v}$, respectively. Taking the extrema over $v$
gives $\Ric_{p}$ and $\Ric^{p}$. In particular, $\Ric_{1}=\min\sec$
and $\Ric^{1}=\max\sec$. We use $x_{+}=\max\{x,0\}$ and take an
empty sum to be zero.
\begin{example}[Projective spaces]
\label{ex:projective-spaces} Give $\CP^{d}$, $\mathbb{H}P^{d}$,
and the Cayley plane their symmetric metrics with $\max\sec=4c$,
where $c>0$, and write $n$ for the real dimension. In every direction
the Jacobi eigenvalues are $4c$ with multiplicity $h=1,3,7$, respectively,
and $c$ with multiplicity $n-1-h$ \cite[Chapter~7]{Besse}. In the
complex case the $4c$-eigenspace is spanned by $Jv$. Counting eigenvalues
gives 
\begin{align*}
\Ric_{p} & =c\bigl(p+3(p-n+1+h)_{+}\bigr),\\
\Ric^{p} & =c\bigl(p+3\min\{p,h\}\bigr).
\end{align*}
Taking traces gives $\Ric=(n-1+3h)c\,g$ and $\Scal=n(n-1+3h)c$.
The minimum sectional curvature is $c$ if $n-1>h$ and $4c$ on a
projective line. Taking $c=\frac{1}{4}$ gives the three scalar curvatures
in \eqref{eq:gu-xu-even}. On $\CP^{d}$ with $c=1$ we have $\Ric^{p}=p+3$
for every $p$, whereas $\Ric_{p}=p$ for $p\leq n-2$ and $\Ric_{n-1}=n+2$.
The powers of the Kähler form give $b_{2i}=1$ for $0\leq i\leq d$.
Thus the metric realizes equality in \eqref{eq:projective-upper}
and, when $n=2p$ and $p$ is even, in \eqref{eq:prescribed-pinching}.
On $\CP^{2}$ the values $\Ric^{2}=5$ and $\Scal=24$ also explain
the dimension restriction in Theorem~\ref{thm:upper-homology}. 
\end{example}

For a Riemannian product, write a unit vector as $v=(\sqrt{s}\,u,\sqrt{1-s}\,w)$
with $u,w$ unit. The spectrum on $v^{\perp}$ consists of the eigenvalues
of $s\mathcal{J}_{u}$ in the first factor, those of $(1-s)\mathcal{J}_{w}$
in the second, and one zero. For fixed $u,w$, the largest $p$-term
sum is convex in $s$ and the smallest is concave, since each is the
extremum of finitely many affine functions. It therefore suffices
to take $v$ in one factor and append as many zeros to its Jacobi
spectrum as the dimension of the other factor.
\begin{example}[Round cylinders and their quotients]
\label{ex:cylinder} On $\R\times S^{n-1}(c)$, $c>0$, a line direction
has zero Jacobi operator. A unit spherical direction has one zero
eigenvalue and $n-2$ eigenvalues equal to $c$. Hence $\Ric_{p}=0$
and $\Ric^{p}=c\min\{p,n-2\}$. The sectional curvatures range from
$0$ to $c$, and $\Scal=(n-1)(n-2)c$. These formulas hold on $S^{1}\times S^{n-1}(c)$
and on the mapping torus of any isometry of the spherical factor.
The circle product has $b_{1}=1$ and attains equality in \eqref{eq:upper-pinching}
and in Corollary~\ref{cor:upper-sectional}. The mapping torus of
an orientation-reversing isometry is nonorientable, so the spherical
factor in the cylinder conclusion need only split on the universal
cover.

For $c=1$ and $n\geq6$, the circle product has $\max\sec=1$ and
$\frac{\Scal}{n(n-1)}=\frac{n-2}{n}>\frac{3}{5}$. Its fundamental
group is infinite, giving a counterexample to Gu and Xu's first conjecture
\cite[Conjecture~1]{GX}. 
\end{example}

\begin{example}[Products of round spheres]
\label{ex:sphere-products} Let $M=S^{k}(a)\times S^{n-k}(b)$, where
$2\leq k\leq\frac{n}{2}$ and $a,b>0$ are the sectional curvatures
of the factors. For a unit vector tangent to the first factor, the
Jacobi operator has $k-1$ eigenvalues equal to $a$. For one tangent
to the second factor, it has $n-k-1$ eigenvalues equal to $b$. The
remaining eigenvalues are zero in each case. Hence 
\begin{align*}
\Ric_{p} & =\min\{a(p+k-n)_{+},b(p-k)_{+}\},\\
\Ric^{p} & =\max\{a\min\{p,k-1\},b\min\{p,n-k-1\}\}.
\end{align*}
The sectional curvatures range from $0$ to $\max\{a,b\}$, and $\Scal=k(k-1)a+(n-k)(n-k-1)b$.
The volume form of each factor gives a nonzero cohomology class. For
$k<\frac{n}{2}$, choosing $a=\frac{k}{k-1}$ and $b=1$ gives $\Ric^{k}=k$
and $\Scal=k^{2}+(n-k)(n-k-1)$. This includes $S^{3}(\frac{3}{2})\times S^{10}(1)$,
where $\Ric^{3}=3$, $\Scal=99$ and $b_{3}=1$.

The product $S^{2}(1)\times S^{n-2}(1)$ has $\max\sec=1$ and $b_{2}>0$.
Its scalar curvature is $\Scal=2+(n-2)(n-3)=n^{2}-5n+8$. Thus a coefficient
$c$ for which $\max\sec<c\Scal$ forces vanishing of Betti numbers
on simply connected $n$-manifolds must satisfy $c\leq1/(n^{2}-5n+8)$.
For $n\geq9$, 
\[
5\Scal-3n(n-1)\max\sec=2(n^{2}-11n+20)>0.
\]
Since $b_{2}=1$ in these dimensions, this also disproves Gu and Xu's
first conjecture under simple connectivity. The Ricci eigenvalues
are $1$ and $n-3$. Xu and Gu \cite[Conjecture~A]{XG} conjectured
isometric rigidity under the same strict pinching for closed Einstein
manifolds.

For the second conjecture, the same product gives 
\[
\begin{alignedat}{2}4\Scal-n(n+2) & =(n-2)(3n-16)>0 & \qquad & (n\geq6),\\
4\Scal-n(n+8) & =(n-8)(3n-4)\geq0 &  & (n\geq8).
\end{alignedat}
\]
The second inequality is an equality at $n=8$, and at $n=16$ we
have $\Scal=184>144$. Thus \eqref{eq:gu-xu-even} holds in every
even dimension $n\geq6$. Since $b_{2}>0$ and the symmetric metric
has rank two, the product gives a counterexample in each of these
dimensions. 
\end{example}

In dimension 4, \eqref{eq:gu-xu-even} gives $\max\sec\leq1\leq\Scal/6$.
Under simple connectivity, the biorthogonal classification of Costa
and Ribeiro \cite[Theorem~1 and Corollary~1]{CR} therefore gives
$S^{4}$ up to diffeomorphism or $\CP^{2}$ with a scaled Fubini--Study
metric.
\begin{example}[Products with a projective factor]
\label{ex:projective-products} Let $M=\CP^{k/2}\times T^{m-k}$,
where $k$ is even and $2\leq k<m$. Give the projective factor holomorphic
sectional curvature $4c>0$ and the torus a flat metric. For $1\leq p\leq m-1$,
we have $\Ric_{p}=0$ and $\Ric^{p}=c\bigl(3+\min\{p,k-1\}\bigr)$.
The sectional curvatures range from $0$ to $4c$, and $\Scal=k(k+2)c$.
A power of the Kähler form and its product with a class from a circle
factor give the even and odd classes used in Proposition~\ref{prop:optimal-asymptotic}. 
\end{example}

\begin{example}[The homogeneous nearly Kähler metric on $S^{3}\times S^{3}$]
\label{ex:nearly-kahler} Use the normal homogeneous presentation
$\mathrm{SU}(2)^{3}/\Delta\mathrm{SU}(2)$ and identify $\mathfrak{su}(2)$
with Euclidean $\R^{3}$ with its cross product. With this normalization,
$\Ric=\frac{5}{6}g$ and $\Scal=5$. The intermediate Ricci curvatures
satisfy 
\begin{align*}
24(\Ric_{p})^{5}_{p=1} & =(0,1,2,11,20),\\
24(\Ric^{p})^{5}_{p=1} & =(9,18,19,20,20).
\end{align*}
In particular, $\min\sec=0$ and $\max\sec=\frac{3}{8}$, as in Iliashenko's
computation \cite[Section~6.2]{Iliashenko} after rescaling from $\Ric=5g$.

To compute these values let $U=(1,1,1)^{\perp}\subset\R^{3}$. Tangent
vectors $X,Y\in U\otimes\R^{3}$ are triples with zero sum, and the
normal homogeneous curvature formula \cite[Section~3]{DGM} gives
\[
4\langle\mathcal{J}_{X}Y,Y\rangle=\sum_{i}|X_{i}\times Y_{i}|^{2}+\left|\sum_{i}X_{i}\times Y_{i}\right|^{2}.
\]
For unit $X$, its singular value decomposition gives $X_{i}=as_{i}e_{1}+bt_{i}e_{2}$,
where $s,t$ are orthonormal in $U$ and $a^{2}+b^{2}=1$. Polarizing
$\sum_{i}w^{4}_{i}=\frac{1}{2}|w|^{4}$ on $U$ gives the three blocks
of $24\mathcal{J}_{X}$ on the pairs $(s\otimes e_{1},t\otimes e_{2})$,
$(s\otimes e_{2},t\otimes e_{1})$ and $(s\otimes e_{3},t\otimes e_{3})$.
They are 
\[
\begin{pmatrix}b^{2} & -ab\\
-ab & a^{2}
\end{pmatrix},\qquad\begin{pmatrix}9a^{2} & -7ab\\
-7ab & 9b^{2}
\end{pmatrix},\qquad\text{and}\qquad\begin{pmatrix}1+8a^{2} & 0\\
0 & 1+8b^{2}
\end{pmatrix}.
\]
On $X^{\perp}$ the first block contributes the eigenvalue 1. The
diagonal block has both eigenvalues in $[1,9]$. The middle block
has trace 9 and determinant $32a^{2}b^{2}$. Its eigenvalues therefore
belong to $[0,9]$, and at most one is below 1. The trace on $X^{\perp}$
is 20. At $b=0$ the spectrum is $0,1,1,9,9$. Thus the smallest sums
of orders one, two and three are $0,1,2$, and the largest sums of
orders one and two are $9,18$. Complementarity gives the remaining
values.

Here $b_{3}=2$. For $p=1$ we have $\max\sec=\frac{3}{8}<\frac{5}{12}=\frac{\Scal}{12}$,
so \eqref{eq:projective-upper} holds with strict inequality. For
$p=2$, the bound fails since $\Ric^{2}=\frac{3}{4}>\frac{25}{48}$.
The Riemannian holonomy of this strict nearly Kähler six-manifold
is $\mathrm{SO}(6)$ \cite[proof of Theorem~9(ii)]{ACSpin}, so nonzero
harmonic 3-forms cannot be parallel. Thus Theorem~\ref{thm:upper-einstein}
can fail in degree $p+2$. 
\end{example}

\begin{example}[Algebraic tensors from the Fubini--Study metric]
\label{ex:projective-tensors} On a Hermitian subspace $H\subset\R^{n}$
of real dimension $2j\geq4$, use holomorphic sectional curvature
4 and extend $T=R_{\mathrm{FS}}-I|_{H}$ and $E=4I|_{H}-R_{\mathrm{FS}}$
by zero to $\R^{n}$. For an orthonormal pair $v,w$, their projections
to $H$ give $T(v,w,v,w)=3\langle Jv_{H},w_{H}\rangle^{2}$. For a
unit vector $v$ put $s=|v_{H}|^{2}$. When $s>0$, the $3s$-eigenspace
of the Jacobi operator is $\mathbb{R}Jv_{H}$ for $T$ and $H\cap\{v_{H},Jv_{H}\}^{\perp}$
for $E$. In each case the other eigenvalues are zero. When $s=0$
both operators vanish. Writing $r=1$ for $T$ and $r=2j-2$ for $E$,
we obtain $\min\sec=0$, $\max\sec=3$, and $\Scal=6jr$. The largest
$p$-term sum is $\Ric^{p}=3\min\{p,r\}$, and the smallest is 
\[
\Ric_{p}=\begin{cases}
0, & 2j<n,\\
3(p-n+1+r)_{+}, & 2j=n.
\end{cases}
\]

Choose a nonzero $(j,0)$-form $\Omega$ on $H$ and pull it back
by orthogonal projection to $\mathbb{R}^{n}$. The Kähler bivector
$F$ satisfies $|F|^{2}=j$. For $u,v\in H$ we have 
\[
R_{\mathrm{FS}}(u\wedge v)=u\wedge v+Ju\wedge Jv+2\langle F,u\wedge v\rangle F.
\]
The first two terms vanish on $\mathfrak{u}(j)^{\perp}$ and give
twice the identity on $\mathfrak{u}(j)$. Hence the curvature operator
has eigenvalue $2(j+1)$ on $F$ and eigenvalue 2 on $\mathfrak{su}(j)$.
The latter algebra annihilates $\Omega$ since the determinant of
a special unitary transformation is one. On $\Omega$ the unit bivector
$\frac{1}{\sqrt{j}}F$ acts by $\pm i\sqrt{j}$. Substituting in \eqref{eq:q-definition}
gives $Q_{j}(R_{\mathrm{FS}})\Omega=2j(j+1)\Omega$. Since $Q_{j}(I|_{H})\Omega=j^{2}\Omega$,
we obtain $Q_{j}(T)\Omega=j(j+2)\Omega$. Using $\Scal(T)=6j$, we
conclude that $R=I-tT$ with $t>0$ satisfies 
\begin{equation}
\begin{aligned}\Scal(R) & =n(n-1)-6jt,\\
Q_{j}(R)\Omega & =\bigl(j(n-j)-tj(j+2)\bigr)\Omega.
\end{aligned}
\label{eq:projective-model-shift}
\end{equation}
If $H^{\perp}\ne0$, every plane through a unit normal has $R$-curvature
1. Since $T$ has nonnegative sectional curvature, $\Ric^{p}(R)=p$
for $1\leq p\leq n-1$. 
\end{example}

\section{Intermediate Ricci curvature and the Weitzenböck curvature term}

\label{sec:complementary-jacobi}

Throughout this section $p$ is the order of the intermediate Ricci
curvature and $j$ is the form degree. As in the proof of \cite[Theorem~1.4]{LMPYau},
we apply the frame identity in degrees $j$ and $n-j$. An upper bound
for the Ricci curvature of each restriction gives two inequalities
whose sum, after division by their coefficients, eliminates the ambient
Ricci tensor.

\begin{theorem}\label{thm:upper-flags} Let $n\geq4$ and fix $1\leq p\leq n-2$.
For $1\leq j\leq n-1$, set 
\[
a_{j}=\max\left\{ n-j+2,\frac{j(p+3)}{n-p-1}\right\} \quad\text{and}\quad C^{(p)}_{n,j}=\frac{a_{j}a_{n-j}}{3(a_{j}+a_{n-j})}.
\]
If an algebraic curvature tensor $E$ on $\R^{n}$ has nonnegative
$p$th intermediate Ricci curvature, then 
\[
Q_{j}(E)\leq C^{(p)}_{n,j}\Scal(E)\Id.
\]
Consequently every algebraic curvature tensor $R$ satisfies 
\begin{equation}
Q_{j}(R)\geq\left(C^{(p)}_{n,j}\Scal(R)-\frac{n(n-1)C^{(p)}_{n,j}-j(n-j)}{p}\Ric^{p}(R)\right)\Id.\label{eq:upper-all-flags}
\end{equation}
The coefficient $n(n-1)C^{(p)}_{n,j}-j(n-j)$ in \eqref{eq:upper-all-flags}
is positive. \end{theorem}
\begin{proof}
We claim that, for every $(j+1)$-plane $H$, 
\begin{equation}
\Ric(E|_{H})\leq t_{j}\Ric(E)|_{H},\label{eq:upper-flag-restriction}
\end{equation}
where $t_{j}=\max\left\{ 1,\frac{j}{n-p-1}\right\} $ and $1\leq j\leq n-1$.

To see this, we fix a unit vector $v\in H$ and extend it to an orthonormal
basis $v,e_{1},\ldots,e_{n-1}$ of $\R^{n}$ such that $H=\spann\{v,e_{1},\ldots,e_{j}\}$.
If $j\leq n-p-1$, then $n-j-1\geq p$, so $\Ric_{p}(E)\geq0$ implies
$\Ric_{n-j-1}(E)\geq0$. Hence 
\begin{align*}
\Ric(E)|_{H}(v,v) & =\sum^{j}_{i=1}E(v,e_{i},v,e_{i})+\sum^{n-1}_{i=j+1}E(v,e_{i},v,e_{i})\\
 & \geq\Ric(E|_{H})(v,v)+\Ric_{n-j-1}(E)\\
 & \geq\Ric(E|_{H})(v,v).
\end{align*}
If $j>n-p-1$, we keep the first $n-p-1$ vectors among $e_{1},\ldots,e_{j}$.
The remaining $p$ vectors in $v^{\perp}$ give a Jacobi sum at least
$\Ric_{p}(E)$. Thus 
\begin{align*}
\Ric(E)|_{H}(v,v) & =\sum^{n-p-1}_{i=1}E(v,e_{i},v,e_{i})+\sum^{n-1}_{i=n-p}E(v,e_{i},v,e_{i})\\
 & \geq\sum^{n-p-1}_{i=1}E(v,e_{i},v,e_{i})+\Ric_{p}(E)\\
 & \geq\sum^{n-p-1}_{i=1}E(v,e_{i},v,e_{i}).
\end{align*}
Averaging over all $(n-p-1)$-element subsets of the first $j$ directions
counts each direction with frequency $(n-p-1)/j$. Thus 
\[
\Ric(E)|_{H}(v,v)\geq\frac{n-p-1}{j}\sum^{j}_{i=1}E(v,e_{i},v,e_{i})=\frac{n-p-1}{j}\Ric(E|_{H})(v,v).
\]
This proves \eqref{eq:upper-flag-restriction} in both cases.

Fix a $j$-form $\omega$ and an orthonormal frame $\mathcal{B}$.
As in the proof of \cite[Lemma~3.2]{LMPYau}, we use the Hodge star
on each coordinate $(j+1)$-plane $H$. Orient $H$ by the order of
its basis vectors in $\mathcal{B}$ and let $u_{H}$ be the metric
dual of $*_{H}(\omega|_{H})$. For any covector $\xi$, the defining
property of the Hodge star gives 
\[
(\omega\wedge\xi)|_{H}=\langle*_{H}(\omega|_{H}),\xi|_{H}\rangle\,\operatorname{vol}_{H}=\xi(u_{H})\operatorname{vol}_{H}.
\]
The coordinate volume forms constitute an orthonormal basis of $\Lambda^{j+1}(\R^{n})^{*}$,
so summing the squares of these coefficients gives 
\[
\sum_{H}\xi(u_{H})^{2}=|\omega\wedge\xi|^{2}=|\xi\wedge\omega|^{2}.
\]
Apply this identity to the covectors in an orthonormal eigenbasis
of $\Ric(E)$, weighting each term by the corresponding eigenvalue.
Since $|\xi\wedge\omega|^{2}=|\omega|^{2}-|\iota_{\xi^{\sharp}}\omega|^{2}$
for unit $\xi$, we obtain 
\[
\sum_{H}\Ric(E)(u_{H},u_{H})=\Scal(E)|\omega|^{2}-\langle\Ric(E)^{[j]}\omega,\omega\rangle.
\]
By Hodge duality on each $H$ and \eqref{eq:upper-flag-restriction},
\[
\langle B^{(j)}_{\mathcal{B}}(E)\omega,\omega\rangle=\sum_{H}\Ric(E|_{H})(u_{H},u_{H})\leq t_{j}\sum_{H}\Ric(E)(u_{H},u_{H}).
\]
Substituting the preceding identity and averaging over $\mathcal{B}$
gives, by \eqref{eq:average}, 
\begin{equation}
3Q_{j}(E)\leq\bigl((n+2)t_{j}-j\bigr)\bigl(\Scal(E)\Id-\Ric(E)^{[j]}\bigr).\label{eq:degree-frame-bound}
\end{equation}

By definition, 
\[
(n+2)t_{j}-j=\max\left\{ n-j+2,\frac{j(p+3)}{n-p-1}\right\} =a_{j}.
\]
Apply \eqref{eq:degree-frame-bound} in degree $n-j$ to $*\omega$.
The Hodge identities \eqref{eq:q-hodge} and \eqref{eq:hodge-derivation}
take $Q_{n-j}(E)$ to $Q_{j}(E)$ and $\Scal(E)\Id-\Ric(E)^{[n-j]}$
to $\Ric(E)^{[j]}$. The two estimates on $j$-forms are therefore
\begin{equation}
\frac{3}{a_{j}}Q_{j}(E)\leq\Scal(E)\Id-\Ric(E)^{[j]}\label{eq:upper-direct-ric}
\end{equation}
and 
\begin{equation}
\frac{3}{a_{n-j}}Q_{j}(E)\leq\Ric(E)^{[j]}.\label{eq:upper-complementary-ric}
\end{equation}
Adding gives $Q_{j}(E)\leq C^{(p)}_{n,j}\Scal(E)\Id$ by the definition
of $C^{(p)}_{n,j}$.

For an arbitrary curvature tensor $R$, set $E=\frac{1}{p}\Ric^{p}(R)I-R$.
On every orthonormal $(p+1)$-frame $v,e_{1},\ldots,e_{p}$, 
\[
\sum^{p}_{i=1}E(v,e_{i},v,e_{i})=\Ric^{p}(R)-\sum^{p}_{i=1}R(v,e_{i},v,e_{i})\geq0.
\]
Since $Q_{j}(I)=j(n-j)\Id$ and $\Scal(I)=n(n-1)$, the bound for
$Q_{j}(E)$ gives 
\[
\frac{j(n-j)}{p}\Ric^{p}(R)\Id-Q_{j}(R)\leq C^{(p)}_{n,j}\left(\frac{n(n-1)}{p}\Ric^{p}(R)-\Scal(R)\right)\Id.
\]
Rearranging gives \eqref{eq:upper-all-flags}. To see that its coefficient
$n(n-1)C^{(p)}_{n,j}-j(n-j)$ is positive, observe that 
\[
a_{j}\geq\frac{j(p+3)}{n-p-1}>\frac{3j}{n-1}\quad\text{and}\quad a_{n-j}\geq\frac{(n-j)(p+3)}{n-p-1}>\frac{3(n-j)}{n-1}.
\]
Hence 
\[
\frac{1}{C^{(p)}_{n,j}}=\frac{3}{a_{j}}+\frac{3}{a_{n-j}}<\frac{n-1}{j}+\frac{n-1}{n-j}=\frac{n(n-1)}{j(n-j)}.
\]

If a nonzero form $\omega$ attains the upper bound for $Q_{j}(E)$,
then equality holds on $\omega$ in both \eqref{eq:upper-direct-ric}
and \eqref{eq:upper-complementary-ric}. In particular, 
\begin{equation}
\Ric(E)^{[j]}\omega=\frac{a_{j}}{a_{j}+a_{n-j}}\Scal(E)\omega.\label{eq:upper-flag-ric-equality}
\end{equation}
For every $(j+1)$-plane $H$, the metric dual of $*_{H}(\omega|_{H})$
then lies in the kernel of $t_{j}\Ric(E)|_{H}-\Ric(E|_{H})$. Indeed,
the quadratic form of this difference contributes a continuous nonnegative
summand to the frame average, so equality forces it to vanish in every
frame. The same argument applies to $*\omega$ in degree $n-j$. 
\end{proof}

The coefficient $C^{(p)}_{n,j}$ in Theorem~\ref{thm:upper-flags}
is sharp in the following two families. Let $R_{\mathrm{FS}}$ be
the Fubini--Study curvature tensor with holomorphic sectional curvature
4. If $n=2j$ and $p\leq j-1$, then $C^{(p)}_{n,j}=\frac{j+2}{6}$,
and $R_{\mathrm{FS}}-I$ attains equality on the real part of a complex
volume form on the Hermitian vector space by Example~\ref{ex:projective-tensors}.
If $n$ and $j$ are even and $n-p-1\leq j\leq p+1$, then $E=\frac{p+3}{p}I-R_{\mathrm{FS}}$
attains equality on $F^{j/2}$, where $F$ is the Kähler form. Indeed,
Example~\ref{ex:projective-spaces} gives $\Ric_{p}(E)=0$, and since
$F^{j/2}$ is parallel, 
\[
Q_{j}(E)F^{j/2}=\frac{p+3}{p}j(n-j)F^{j/2}=C^{(p)}_{n,j}\Scal(E)F^{j/2}.
\]

When the form degree is $p$, the coefficients simplify as follows.

\begin{corollary}\label{cor:diagonal-jacobi} Let $n\geq4$ and $1\leq p\leq n-2$.
Set 
\[
a=\max\left\{ n-p+2,\frac{p(p+3)}{n-p-1}\right\} ,\quad b=\frac{(n-p)(p+3)}{n-p-1},\quad C^{(p)}_{n,p}=\frac{ab}{3(a+b)}.
\]
If an algebraic curvature tensor $E$ on $\R^{n}$ has nonnegative
$p$th intermediate Ricci curvature, then 
\[
Q_{p}(E)\leq C^{(p)}_{n,p}\Scal(E)\Id.
\]
Consequently, every algebraic curvature tensor $R$ on $\R^{n}$ satisfies
\begin{equation}
Q_{p}(R)\geq\left(C^{(p)}_{n,p}\Scal(R)-\frac{n(n-1)C^{(p)}_{n,p}-p(n-p)}{p}\Ric^{p}(R)\right)\Id.\label{eq:diagonal-jacobi}
\end{equation}
The coefficient $n(n-1)C^{(p)}_{n,p}-p(n-p)$ is positive. \end{corollary}
\begin{proof}
Set $j=p$ in Theorem~\ref{thm:upper-flags}. Then $a_{p}=a$ and
$a_{n-p}=b$, so \eqref{eq:upper-direct-ric} and \eqref{eq:upper-complementary-ric}
give 
\[
\frac{3}{a}Q_{p}(E)\leq\Scal(E)\Id-\Ric(E)^{[p]}\quad\text{and}\quad\frac{3}{b}Q_{p}(E)\leq\Ric(E)^{[p]}.
\]
Adding gives the estimate for $E$. The bound \eqref{eq:diagonal-jacobi}
and the positivity of its coefficient follow from \eqref{eq:upper-all-flags}. 
\end{proof}

For applications it is convenient to divide by the eigenvalue $p(n-p)$
of $Q_{p}(I)$. Substitution of $a$ and $b$ gives 
\begin{equation}
\frac{C^{(p)}_{n,p}}{p(n-p)}=\begin{cases}
{\displaystyle \frac{(n-p+2)(p+3)}{3p\bigl((n-p)(n+4)-2\bigr)},} & \text{for }n\geq2p+1,\\[5pt]
{\displaystyle \frac{p+3}{3n(n-p-1)},} & \text{for }n\leq2p.
\end{cases}\label{eq:prescribed-endpoint-ratio}
\end{equation}

For the orders $p$ and degrees $j$ in Theorem~\ref{thm:upper-flags},
the upper bound on a Jacobi sum may also depend on its distinguished
direction. Let $h$ be a symmetric bilinear form such that each $p$-term
sum of $R$ through a unit vector $v$ is at most $h(v,v)$. With
$t_{j}$ as in \eqref{eq:upper-flag-restriction}, set $u_{j}=\frac{1}{p}\bigl((n-1)t_{j}-j\bigr)$.
Writing $L=\Ric(R)$ and $S=\Scal(R)$, we obtain 
\begin{align}
3Q_{j}(R) & \geq a_{j}(S\Id-L^{[j]})-(n+2)u_{j}(\tr h\,\Id-h^{[j]}),\nonumber \\
3Q_{j}(R) & \geq a_{n-j}L^{[j]}-(n+2)u_{n-j}h^{[j]}.\label{eq:upper-quadratic-flags}
\end{align}
Indeed, on a $(j+1)$-plane $H$ one has $\Ric(R|_{H})\geq t_{j}L|_{H}-u_{j}h|_{H}$.
For $n-j-1\geq p$, average over $p$ of the $n-j-1$ normal directions.
For $n-j-1<p$, fix all normal directions and average the remaining
$j+p+1-n$ directions in $H\cap v^{\perp}$. Summing over coordinate
planes and using \eqref{eq:average} in the two complementary degrees
gives \eqref{eq:upper-quadratic-flags}. In the central range $n-p-1\leq j\leq p+1$
one has $\frac{u_{j}}{a_{j}}=\frac{u_{n-j}}{a_{n-j}}=\frac{1}{p+3}$,
so both tensor actions cancel and 
\[
Q_{j}(R)\geq\frac{j(n-j)}{3n(n-p-1)}\big((p+3)\Scal(R)-(n+2)\tr h\big)\Id.
\]

The same argument gives a lower estimate even when the order $p$
exceeds the form degree. With $E$ as in Theorem~\ref{thm:upper-flags},
put 
\[
\beta_{j}=j+(n+2)\frac{\max\{p-j,0\}}{n-p-1}.
\]
Then 
\[
Q_{j}(E)\geq-\frac{\beta_{j}\beta_{n-j}}{3(\beta_{j}+\beta_{n-j})}\Scal(E)\Id.
\]
Indeed, if $j\geq p$ then $\Ric(E|_{H})\geq0$ for every $(j+1)$-plane
$H$. If $j<p$, fix the $j$ directions of an orthonormal basis of
$H\cap v^{\perp}$ for a unit vector $v\in H$, and average over choices
of $p-j$ normal directions. This gives $\Ric(E|_{H})\geq-\frac{p-j}{n-p-1}\Ric(E)|_{H}$.
Averaging in complementary degrees as in \eqref{eq:upper-direct-ric}
and \eqref{eq:upper-complementary-ric} gives 
\begin{align*}
\frac{3}{\beta_{j}}Q_{j}(E) & \geq\Ric(E)^{[j]}-\Scal(E)\Id,\\
\frac{3}{\beta_{n-j}}Q_{j}(E) & \geq-\Ric(E)^{[j]}.
\end{align*}
Adding gives the asserted bound. For $p\leq j\leq n-p$ this recovers
$Q_{j}(E)\geq-\frac{j(n-j)}{3n}\Scal(E)\Id$ from \cite[Theorem~1.4]{LMPYau}.

\section{Einstein metrics and projective rigidity}

\label{sec:range}

The complementary-degree inequality of Section~\ref{sec:complementary-jacobi}
gives a scalar bound for $Q_{j}$ when the metric is Einstein. We
classify the Einstein algebraic curvature tensors that attain equality
in \eqref{eq:projective-upper} and have a nonzero form in the kernel
of $Q_{j}$ for $1\leq j\leq\min\{p,n/2\}$. We apply this classification
to the holonomy average in the proof of Theorem~\ref{thm:upper-einstein}.

\subsection{Equality for algebraic curvature tensors}

\label{sec:einstein-prescribed}

Let $1\leq p\leq n-2$ and $j\leq p+1$. Then $n-j\geq n-p-1$, so
$a_{n-j}=\frac{(n-j)(p+3)}{n-p-1}$ in \eqref{eq:upper-complementary-ric}.
Substituting $E=\frac{1}{p}\Ric^{p}(R)I-R$ into that inequality gives
\begin{equation}
3Q_{j}(R)\geq\frac{n-j}{n-p-1}\left((p+3)\Ric(R)^{[j]}-j(n+2)\Ric^{p}(R)\Id\right).\label{eq:upper-ricci-trace}
\end{equation}
If also $n-j\leq p+1$, divide \eqref{eq:upper-ricci-trace} in degree
$j$ by $n-j$ and its Hodge dual in degree $n-j$ by $j$. Adding
replaces the two Ricci terms by their trace and gives 
\begin{equation}
Q_{j}(R)\geq\frac{j(n-j)}{3n(n-p-1)}\bigl((p+3)\Scal(R)-n(n+2)\Ric^{p}(R)\bigr)\Id.\label{eq:upper-central-flags}
\end{equation}
For even $n$ and even $j$ in this range, the Fubini--Study metric
on $\CP^{\frac{n}{2}}$ yields equality. Normalizing the holomorphic
sectional curvature to be 4 gives $\Scal=n(n+2)$ and $\Ric^{p}=p+3$.
Raising the parallel Kähler form to the power $\frac{j}{2}$ gives
a nonzero form in the kernel of $Q_{j}(R)$.

Equality in the complementary-degree estimate will constrain the image
of a Jacobi operator. The following lemma turns that constraint into
a rank bound. For an oriented plane $A$, let $\iota_{A}$ denote
contraction with its unit volume multivector, with $\iota_{\{0\}}\omega=\omega$.

\begin{lemma}\label{lem:upper-contracted-rank} Let $0\ne\omega\in\Lambda^{j}V^{*}$,
$2\leq j\leq\frac{n}{2}$, where $V$ is Euclidean of dimension $n$.
Let $D_{v}$ be an endomorphism of $V$ depending real analytically
on $v\in S(V)$. Suppose that $\operatorname{im}D_{v}\subset A$ whenever
$A$ is a $(j-1)$-plane and $\iota_{A}\omega$ is a nonzero multiple
of $v^{\flat}$. If $D_{v}\ne0$ for one such contraction, then $\operatorname{rank}D_{v}\leq1$
for every unit $v$. \end{lemma}
\begin{proof}
Choose a contracting plane $A$ with $D_{v}\ne0$ and write $A=L\oplus\R u$
with $u\perp L$ and $\operatorname{im}D_{v}\not\subset L$. If $0\ne z\in L^{\perp}$
satisfied $\iota_{z}\iota_{L}\omega=0$, then $z\notin\R u$ and the
hypothesis would give 
\[
\begin{aligned}\iota_{u+z}\iota_{L}\omega & =\iota_{u}\iota_{L}\omega\in\R v^{\flat}\setminus\{0\},\\
\operatorname{im}D_{v} & \subset(L+\R u)\cap(L+\R(u+z))=L.
\end{aligned}
\]
This contradiction shows that $\iota_{L}\omega$ is nondegenerate
on $L^{\perp}$.

Let a positively oriented orthonormal frame determine $L=\spann\{e_{1},\ldots,e_{j-2}\}$
and $v=e_{n}$. By the preceding paragraph, the set of frames for
which $\iota_{L}\omega$ is nondegenerate on $L^{\perp}$ is nonempty
and open. For every such frame, choose $u\in L^{\perp}$ with $\iota_{u}\iota_{L}\omega=v^{\flat}$.
Then 
\[
\operatorname{im}D_{v}\subset L+\R u\quad\Longrightarrow\quad\Lambda^{2}\bigl(\operatorname{pr}_{L^{\perp}}D_{v}\bigr)=0.
\]
The matrix entries of $\operatorname{pr}_{L^{\perp}}D_{v}$ depend
real analytically on the frame. Their $2\times2$ minors vanish on
a nonempty open subset of the connected group $\mathrm{SO}(V)$, and
therefore vanish for every frame.

Fix $v\in S(V)$ and $x,y\in\operatorname{im}D_{v}$. Since 
\[
\dim\bigl(\spann\{v,x,y\}^{\perp}\bigr)\geq n-3\geq j-2,
\]
we may take $L\subset\spann\{v,x,y\}^{\perp}$ of dimension $j-2$.
Thus 
\[
x\wedge y=(\operatorname{pr}_{L^{\perp}}x)\wedge(\operatorname{pr}_{L^{\perp}}y)=0,
\]
which proves $\operatorname{rank}D_{v}\leq1$. 
\end{proof}

\begin{proposition}\label{prop:einstein-algebraic-equality} Let
$R$ be an Einstein algebraic curvature tensor on $\R^{n}$, $n\geq4$,
with $\Ric(R)=\rho g$, $1\leq p\leq n-2$, and $\Ric^{p}(R)\leq\frac{p+3}{n+2}\rho$.
Suppose $R\ne0$. If $Q_{j}(R)\omega=0$ for some $0\ne\omega\in\Lambda^{j}$
and $1\leq j\leq\min\{p,\frac{n}{2}\}$, then $n$ and $j$ are even.
There is an orthogonal complex structure with Kähler form $F$ for
which $R$ is the complex space form tensor of holomorphic sectional
curvature $\frac{4}{n+2}\rho$ and $\omega$ is a multiple of $F^{\frac{j}{2}}$.
These tensors and forms yield equality. \end{proposition}
\begin{proof}
Averaging the $p$-term Jacobi sums and using the pinching gives 
\[
\frac{p\rho}{n-1}\leq\Ric^{p}(R)\leq\frac{p+3}{n+2}\rho,\qquad\frac{p+3}{n+2}-\frac{p}{n-1}=\frac{3(n-p-1)}{(n+2)(n-1)}>0.
\]
Thus $\rho\geq0$. If $\rho=0$, then $\Ric_{p}(-R)\geq0$ and $\Scal(-R)=0$,
forcing $R=0$ by Section~\ref{sec:prelim}. Rescale so that $\rho=n+2$.
Since $Q_{1}(R)=\rho\Id$, we have $j\geq2$. Taking complementary
Jacobi sums gives 
\[
\Ric_{n-p-1}(R-I)=p+3-\Ric^{p}(R)\geq0,\qquad\Ric(R-I)=3g.
\]
Let $D_{v}$ be the Jacobi operator of $R-I$ for unit $v$, extended
by $D_{v}v=0$. By averaging, $\tr_{L}D_{v}\geq0$ for every $L\subset v^{\perp}$
of dimension at least $n-p-1$.

Since $\Ric(R-I)=3g$, the frame identity \eqref{eq:average} gives
\[
(n+2)\overline{B}_{n-j}(R-I)=3Q_{n-j}(R-I)+3j(n-j)\Id=3Q_{n-j}(R).
\]
The right side annihilates $*\omega$ by \eqref{eq:q-hodge}. Since
$n-j\geq n-p-1$, each summand in the frame average on $*\omega$
is nonnegative and hence vanishes in every frame. Fix a $(j-1)$-plane
$A$ with $\iota_{A}\omega\in\R v^{\flat}\setminus\{0\}$ and put
$W=(A+\R v)^{\perp}$. The Hodge dual of $(*\omega)|_{A^{\perp}}$
on $A^{\perp}$ is $\pm\iota_{A}\omega$. Thus the summand for $A^{\perp}$
gives 
\[
\tr_{W}D_{v}=\Ric\bigl((R-I)|_{A^{\perp}}\bigr)(v,v)=0.
\]
Hence $W$ minimizes the trace among $(n-j)$-planes in $v^{\perp}$
and is $D_{v}$-invariant by first variation. For every unit $w\in W$,
\[
\langle D_{v}w,w\rangle=-\tr_{W\cap w^{\perp}}D_{v}\leq0,\qquad\dim(W\cap w^{\perp})=n-j-1\geq n-p-1.
\]
The restriction to $W$ has trace zero, so $D_{v}|_{W}=0$ and $\operatorname{im}D_{v}\subset A$.
In particular, every $p$-plane containing $A$ in $v^{\perp}$ has
Jacobi trace $p+\tr D_{v}=p+3=\Ric^{p}(R)$.

The entries of $D_{v}$ are quadratic in $v$. Lemma~\ref{lem:upper-contracted-rank}
and $\tr D_{v}=3$ give $\operatorname{rank}D_{v}=1$ and $D_{v}\geq0$
for every unit $v$. By Schmidt, Shankar, and Spatzier \cite[Theorem~C]{SSS},
there is a skew-adjoint $J$ such that 
\[
D_{v}=3(Jv)\otimes(Jv),\qquad3|Jv|^{2}=\tr D_{v}=3.
\]
Thus $J^{*}J=\Id$, $J^{2}=-\Id$, and $n$ is even. For orthonormal
$v,w$, 
\[
R(v,w,v,w)=1+3\langle Jv,w\rangle^{2}.
\]
This determines the complex space form tensor by polarization. Restoring
the original scale gives holomorphic sectional curvature $4\rho/(n+2)$.

By Example~\ref{ex:projective-tensors} the curvature operator is
positive on $\mathfrak{u}(n/2)$ and zero on its orthogonal complement.
Hence \eqref{eq:q-definition} gives, for the Kähler form $F$ of
$J$, 
\[
\ker Q_{j}(R)=\bigl(\Lambda^{j}(\R^{n})^{*}\bigr)^{\mathrm{U}(n/2)}=\begin{cases}
\R F^{j/2}, & j\ \text{even},\\
0, & j\ \text{odd}.
\end{cases}
\]
Indeed, rotations of the complex coordinate lines leave only products
of their area forms, and permutations make their coefficients equal.
Since $\omega\ne0$, $j$ is even and $\omega\in\R F^{j/2}$. Example~\ref{ex:projective-spaces}
implies equality for these tensors. 
\end{proof}

\subsection{Rigidity of the metric}
\begin{proof}[Proof of Theorem~\ref{thm:upper-einstein}]
Write $\Ric=\rho g$, so $\Scal=n\rho$. For $1\leq j\leq p+1$,
\eqref{eq:upper-ricci-trace} and \eqref{eq:projective-upper} give
\[
Q_{j}(R)\geq\frac{j(n-j)}{3(n-p-1)}\bigl((p+3)\rho-(n+2)\Ric^{p}(R)\bigr)\Id\geq0.
\]
The Bochner identity \eqref{eq:bochner} implies that harmonic forms
are parallel and, under strict pinching at one point, vanish. Hodge
duality covers the complementary degrees.

Suppose $g$ is nonflat and $b_{j}(M)>0$ with $1\leq\min\{j,n-j\}\leq p$.
Lift a nonzero harmonic form to the universal cover and take its Hodge
dual there if necessary. We obtain a parallel form $\omega$ of degree
$1\leq j\leq p$. The constant $\rho$ is positive by the averaging
argument in Proposition~\ref{prop:einstein-algebraic-equality}.

At a point $x$ of the cover, let $G$ be the closure of its holonomy
group. Since $h^{*}\omega_{x}=\omega_{x}$ for $h\in G$, the average
$\overline{R}=\int_{G}h^{*}R_{x}\,dh$ with respect to Haar probability
measure satisfies 
\begin{align*}
\Ric(\overline{R}) & =\rho g,\qquad\Ric^{p}(\overline{R})\leq\Ric^{p}(R_{x})\leq\frac{p+3}{n+2}\rho,\\
Q_{j}(\overline{R})\omega_{x} & =\int_{G}h^{*}(Q_{j}(R_{x})\omega_{x})\,dh=0.
\end{align*}
The inequality follows by averaging each $p$-term Jacobi sum. By
Proposition~\ref{prop:einstein-algebraic-equality}, $n$ and $j$
are even and $\overline{R}$ is a positive complex space form tensor.
Its largest curvature operator eigenvalue is simple, with eigenspace
the Kähler line $\R F_{x}$ (Example~\ref{ex:projective-tensors}).
The group $G$ preserves $\overline{R}$ and is connected since the
cover is simply connected. Thus $G$ fixes $F_{x}$, and parallel
translation extends $F_{x}$ to a Kähler form on the cover. Let $J$
denote the parallel complex structure.

As in \cite[Lemma~5.2]{LMPYau}, we now average the holomorphic sectional
curvature of the original metric. Since \eqref{eq:projective-upper}
at order $p$ implies the same bound at order one, \eqref{eq:holomorphic-average}
gives on each unit tangent sphere $S_{x}$ 
\[
\sec(X\wedge JX)\leq\Ric^{1}(R_{x})\leq\frac{4\rho}{n+2}=\int_{S_{x}}\sec(Y\wedge JY)\,d\sigma(Y).
\]
Thus every holomorphic plane has sectional curvature $4\rho/(n+2)>0$.
The complete simply connected Kähler cover is therefore a multiple
of the Fubini--Study metric on $\CP^{n/2}$. 
\end{proof}

\section{Upper intermediate Ricci pinching in prescribed degrees}

\label{sec:prescribed-vanishing}

We prove Theorem~\ref{thm:upper-prescribed} by applying Theorem~\ref{thm:upper-flags}
in degrees $p\leq j\leq n-p$. For rigidity we use the holonomy of
a nontrivial parallel form and Theorem~\ref{thm:upper-einstein}.

For $n\geq4$ and $1\leq p\leq n/2$, define 
\begin{equation}
B_{n,p}=\frac{p+3}{n(n+2)}\left(1+\frac{3(n-p)\max\{n-2p-1,0\}}{np(n-p+2)}\right)^{-1}.\label{eq:prescribed-coefficient}
\end{equation}
In terms of the coefficient in Corollary~\ref{cor:diagonal-jacobi},
\eqref{eq:prescribed-endpoint-ratio} gives 
\begin{equation}
B_{n,p}=\frac{pC^{(p)}_{n,p}}{n(n-1)C^{(p)}_{n,p}-p(n-p)}.\label{eq:prescribed-coefficient-conversion}
\end{equation}
The denominator is positive, and 
\[
\frac{p}{n(n-1)}<B_{n,p}\leq\frac{p+3}{n(n+2)}.
\]
Frame averaging gives $\Ric^{p}\geq p\Scal/(n(n-1))$, so \eqref{eq:prescribed-pinching}
implies $\Scal\geq0$.

\subsection{Vanishing and rigidity in prescribed degrees}
\begin{proof}[Proof of Theorem~\ref{thm:upper-prescribed}]
Put $\kappa=\Ric^{p}(R)$ and $E=\frac{\kappa}{p}I-R$. Then $\Ric_{p}(E)=0$
and $\Scal(E)\geq0$. For $p<j<n-p$, both restriction factors in
\eqref{eq:upper-flag-restriction} are 1. At $j=p$, the bounds $a_{p}\geq n-p+2$
and $a_{n-p}\geq p+2$ give $C^{(p)}_{n,p}\geq(p+2)(n-p+2)/(3(n+4))$.
For $p<j<n-p$, the inequality $j(n-j)>p(n-p)$ therefore gives 
\begin{equation}
\frac{C^{(p)}_{n,j}}{j(n-j)}=\frac{1}{3(n+4)}\left(1+\frac{2(n+2)}{j(n-j)}\right)<\frac{C^{(p)}_{n,p}}{p(n-p)}.\label{eq:prescribed-interior-ratio}
\end{equation}
The two endpoint coefficients agree by Hodge duality. Thus for $p\leq j\leq n-p$,
Theorem~\ref{thm:upper-flags} gives 
\begin{align*}
\frac{Q_{j}(R)}{j(n-j)} & \geq\left(\frac{\kappa}{p}-\frac{C^{(p)}_{n,j}}{j(n-j)}\Scal(E)\right)\Id\\
 & \geq\left(\frac{\kappa}{p}-\frac{C^{(p)}_{n,p}}{p(n-p)}\Scal(E)\right)\Id\geq0.
\end{align*}
By \eqref{eq:prescribed-coefficient-conversion}, the last inequality
is precisely \eqref{eq:prescribed-pinching}. In particular, $(n-p)\kappa\geq C^{(p)}_{n,p}\Scal(E)\geq0$.
The Bochner identity \eqref{eq:bochner} shows that harmonic forms
are parallel and vanish if the pinching is strict at one point.

Suppose $g$ is nonflat and a harmonic $j$-form in this range is
nonzero. It is parallel, has constant positive norm, and lies in $\ker Q_{j}(R)$
at every point. Fix a point where $R\ne0$. If $\Scal(E)=0$, then
$E=0$ by Section~\ref{sec:prelim}. This gives $R=\frac{\kappa}{p}I$
with $\kappa>0$, hence $Q_{j}(R)>0$, a contradiction. Thus $\Scal(E)>0$
and $\kappa>0$ at the chosen point. By \eqref{eq:prescribed-interior-ratio}
only the extremal degrees are possible. On the universal cover, take
the Hodge dual if necessary to obtain a parallel $p$-form $\omega$
of unit norm. At a lift of the chosen point, equality holds in both
complementary estimates for $E$. In particular, \eqref{eq:upper-complementary-ric},
equivalently \eqref{eq:upper-ricci-trace} with $j=p$, gives 
\[
Q_{p}(R)\omega=0,\qquad\Ric(R)^{[p]}\omega=\frac{p(n+2)}{p+3}\kappa\,\omega.
\]
For $p=1$ these identities contradict $Q_{1}(R)=\Ric(R)$, so $p\geq2$.

Suppose the cover splits as a nontrivial product $M^{n}=\times^{k}_{i=1}M^{d_{i}}_{i}$,
with factor dimensions $d_{i}$. Künneth's theorem applied to the
parallel form $\omega$ allows us to write $\omega=\sum_{r}\alpha_{r}$,
where $r=(r_{i})$ is a multi-index with $p=\sum_{i}r_{i}$. The sum
runs over distinct multi-indices and each $\alpha_{r}=\alpha_{r_{i}}\wedge\cdots\wedge\alpha_{r_{k}}$with
$\alpha_{r_{i}}$ being a parallel form of degree $r_{i}$ on $M_{i}$,
with $\alpha_{r_{i}}=1$ in case $r_{i}=0$. The Weitzenböck formula
on $M_{i}$ shows that $Q_{r_{i}}(R_{i})\alpha_{r}=0$, with $Q_{0}=0$.
For $d_{i}\leq p+1$, completing the $d_{i}-1$ tangent directions
by mixed planes gives $\Ric(R_{i})\leq\kappa g_{i}$. For $d_{i}\geq p+2$,
apply \eqref{eq:upper-ricci-trace} in dimension $d_{i}$, using $\Ric^{p}(R_{i})\leq\kappa$.
In this case, when $r_{i}>0$, the degree satisfies $1\leq r_{i}\leq p\leq d_{i}-2$,
as required for this estimate. Since $\Ric(R)^{[p]}$ preserves the
factor degrees and the terms with $r_{i}=0$ vanish, we obtain 
\[
\begin{aligned}\frac{p(n+2)}{p+3}\kappa & =\sum_{i}\frac{\langle\Ric(R_{i})^{[r_{i}]}\alpha_{r},\alpha_{r}\rangle}{|\alpha_{r}|^{2}}\\
 & \leq\sum_{i}r_{i}\max\left\{ 1,\frac{d_{i}+2}{p+3}\right\} \kappa<\frac{p(n+2)}{p+3}\kappa,
\end{aligned}
\]
where the strict inequality uses $d_{i}<n$. This shows that the holonomy
must be irreducible.

The parallel $p$-form excludes $\mathrm{SO}(n)$ holonomy. By Berger's
holonomy theorem \cite{Berger1955}, the remaining irreducible cases
are Einstein or Kähler; the irreducible locally symmetric spaces are
Einstein \cite[Chapter~10]{Besse}. In the Kähler case let $F$ be
the parallel Kähler form. At every point, $Q_{2}(R)F=0$, $|F|^{2}=n/2$,
and $\langle\Ric(R)^{[2]}F,F\rangle=\Scal$. Thus \eqref{eq:upper-ricci-trace}
and \eqref{eq:prescribed-pinching} imply that 
\[
0\geq(p+3)\frac{\Scal}{n}-(n+2)\kappa\geq0.
\]
Equality in \eqref{eq:upper-ricci-trace} on $F$ now gives 
\[
\Ric(R)^{[2]}F=\frac{2\Scal}{n}F,\qquad\bigl(\Ric(R)^{[2]}F\bigr)(X,Y)=2F\bigl(\Ric(R)X,Y\bigr),
\]
where the second identity uses the Kähler symmetry of $\Ric(R)$.
Thus $\Ric(R)=(\Scal/n)g$ in this case as well. The contracted Bianchi
identity makes $\Scal$ constant.

Since $\Scal\geq0$ and $B_{n,p}\leq(p+3)/(n(n+2))$, \eqref{eq:prescribed-pinching}
implies \eqref{eq:projective-upper}. Theorem~\ref{thm:upper-einstein}
identifies the universal cover as a multiple of the Fubini--Study
metric and shows that $n$ and $p$ are even. On this metric $\kappa=\frac{p+3}{n(n+2)}\Scal>0$,
so \eqref{eq:prescribed-pinching} forces $n-2p-1\leq0$. Since $2p\leq n$
and $n$ is even it follows that $n=2p$. A deck transformation of
$\CP^{p}$ acts on $H^{2}(\CP^{p};\mathbb{Z})$ by a sign $\varepsilon$.
Its Lefschetz number is $\sum^{p}_{\ell=0}\varepsilon^{\ell}\in\{1,p+1\}$
since $p$ is even. Every deck transformation therefore has a fixed
point and is the identity. 
\end{proof}

\subsection{Asymptotic behavior of the optimal coefficients}

\label{sec:general-optimality}

For $n\geq4$ and $1\leq p\leq\frac{n}{2}$, let $c_{n,p}$ be the
supremum of the constants $c>p/(n(n-1))$ for which the following
holds on every closed connected Riemannian $n$-manifold. If $\Ric^{p}\leq c\Scal$
everywhere with strict inequality at one point, then $b_{j}=0$ for
$p\leq j\leq n-p$. This set is nonempty, since $B_{n,p}>p/(n(n-1))$
is admissible by Theorem~\ref{thm:upper-prescribed}. For such $c$,
averaging the Jacobi sums shows that the pinching implies $\Scal\geq0$.
For $p=1$, Corollary~\ref{cor:upper-sectional} gives the lower
bound $c_{n,1}\geq\frac{1}{(n-1)(n-2)}$ when $n\geq5$. In dimension
4, \eqref{eq:upper-four-pinching} gives $2\Ric(v,v)=\Scal-\Scal(R|_{v^{\perp}})\geq\Scal-6\max\sec$
for every unit $v$. Strict pinching at one point thus makes the fundamental
group finite by the Cheeger--Gromoll splitting theorem. On the compact
universal cover the biorthogonal curvature is at most $\Scal/6$ and
strictly less at that point. The classification of Cao and Li \cite[Theorem~1.3(2)]{CaoLiFour}
then gives a cover diffeomorphic to $S^{4}$, so $c_{4,1}\geq1/6$.
The circle product of Example~\ref{ex:cylinder} gives the reverse
bound in every dimension.

\begin{proposition}\label{prop:optimal-asymptotic} The optimal coefficients
$c_{n,p}$ satisfy 
\[
\lim_{n\to\infty}\max_{1\leq p\leq\lfloor\frac{n}{2}\rfloor}\left|\frac{n^{2}}{p}c_{n,p}-1\right|=0.
\]
\end{proposition}
\begin{proof}
Theorem~\ref{thm:upper-prescribed} and \eqref{eq:prescribed-coefficient-conversion}
give 
\[
c_{n,p}\geq B_{n,p}>\frac{p}{n(n-1)}.
\]
It remains to bound $c_{n,p}$ from above uniformly in $p$.

For $2\leq p<\frac{n}{2}$, the product $S^{p}(\frac{p}{p-1})\times S^{n-p}(1)$
has $\Ric^{p}=p$ and $\Scal=p^{2}+(n-p)(n-p-1)$ by Example~\ref{ex:sphere-products}.
Its first factor contributes a nonzero class in degree $p$, so 
\[
c_{n,p}\leq\frac{p}{p^{2}+(n-p)(n-p-1)}.
\]
For $p=1$, the circle product gives $c_{n,1}\leq\frac{1}{(n-1)(n-2)}$.
These bounds imply $\frac{n^{2}}{p}c_{n,p}\leq1+O(\frac{1}{\sqrt{n}})$
uniformly for $p\leq\sqrt{n}$ as $n\to\infty$.

For $p>\sqrt{n}$ we use projective spaces. In even dimension take
$\CP^{\frac{n}{2}}$ whenever $[p,n-p]$ contains an even degree.
In odd dimension take $\CP^{\frac{n-1}{2}}\times S^{1}$, since the
range contains both $p$ and $p+1$. The remaining case is $n=2p$
with $p$ odd. On $\CP^{p-1}\times T^{2}$ the product of the $\frac{p-1}{2}$-th
power of the Kähler class with a circle class is nonzero in degree
$p$. In all three cases $\Ric^{p}=p+3$ and $\Scal\geq n(n-2)$ by
Examples~\ref{ex:projective-spaces} and~\ref{ex:projective-products}.
Thus 
\[
\frac{n^{2}}{p}c_{n,p}\leq\frac{n}{n-2}\left(1+\frac{3}{p}\right)=1+O\left(\frac{1}{\sqrt{n}}\right).
\]
Together with the uniform lower bound, this proves the asymptotic
estimate. 
\end{proof}

\section{Curvature estimates for two-forms}

\label{sec:two-forms}

We now specialize to tensors with $\Ric_{2}(E)\geq0$. Individual
two-planes can still have negative sectional curvature. To bound $Q_{2}(E)$,
we use the normal form of a 2-form to estimate the contribution of
each pair of its coordinate planes. Berger \cite[Sections~6 and~7]{Berger1960}
estimated the mixed component $R_{1234}$ on an orthonormal four-frame
and used this normal form to bound the Bochner term. For lower bounds
on $Q_{2}$ under nonnegative sectional curvature, Ge \cite[Sections~3 and~4]{Ge}
uses four-frame inequalities. Here the second intermediate Ricci condition
supplies an additional direction in which to test each mixed curvature
component.

\subsection{A mixed curvature estimate}

Fix a 2-form $\omega\in\Lambda^{2}(\R^{n})^{*}$ of norm 1 and write
it in orthogonal normal form, 
\[
\omega=\sum^{r}_{i=1}x_{i}\eta_{i},\quad r=\left\lfloor \frac{n}{2}\right\rfloor ,\quad x_{i}\geq0,\quad\sum^{r}_{i=1}x^{2}_{i}=1,
\]
where $\eta_{i}$ is the area form of an oriented two-plane $P_{i}$
and the planes are mutually orthogonal.

Let $G=\prod_{i}\mathrm{SO}(P_{i})$ act by the identity on the orthogonal
complement of these planes. Each $h\in G$ preserves the orientation
and area of every $P_{i}$, so $h^{*}\eta_{i}=\eta_{i}$. Thus $h^{*}\omega=\sum_{i}x_{i}h^{*}\eta_{i}=\omega$.
Let $\bar{E}=\int_{G}h^{*}E\,dh$, where $dh$ is the product of the
uniform probability measures on the rotation groups. For each orthonormal
triple $(v,u,w)$ we have 
\[
\bar{E}(v,u,v,u)+\bar{E}(v,w,v,w)=\int_{G}\bigl(E(hv,hu,hv,hu)+E(hv,hw,hv,hw)\bigr)\,dh\geq0,
\]
since $(hv,hu,hw)$ is again an orthonormal triple. Thus $\Ric_{2}(\bar{E})\geq0$.
Scalar curvature is a linear contraction invariant under orthogonal
changes of frame, so $\Scal(\bar{E})=\Scal(E)$. Likewise, by \eqref{eq:q-definition},
$Q_{2}(h^{*}E)(h^{*}\omega)=h^{*}(Q_{2}(E)\omega)$. Taking the inner
product with $h^{*}\omega=\omega$ and averaging, we obtain 
\[
\langle Q_{2}(\bar{E})\omega,\omega\rangle=\langle Q_{2}(E)\omega,\omega\rangle.
\]
We may therefore work with the $G$-invariant tensor $\bar{E}$ in
estimating this quadratic form at the chosen $\omega$. We write $E$
for this average below.

Fix two of the planes, say $P_{1}$ and $P_{2}$, and choose oriented
orthonormal bases $e_{1},e_{2}$ and $e_{3},e_{4}$ in them. Their
area forms are $\eta_{1}=e^{1}\wedge e^{2}$ and $\eta_{2}=e^{3}\wedge e^{4}$.
In this basis the bilinear form $\langle E\,\cdot,\cdot\rangle$ on
$\spann\{\eta_{1},\eta_{2}\}$ has matrix 
\[
\begin{pmatrix}E_{1212} & E_{1234}\\
E_{1234} & E_{3434}
\end{pmatrix}.
\]
The diagonal entries are the sectional curvatures of $P_{1}$ and
$P_{2}$. The entry $E_{1234}$ is the component of $E\eta_{1}$ along
$\eta_{2}$.

To compute the corresponding entry of $Q_{2}(E)$ in \eqref{eq:q-definition},
observe that the two derivations must replace both factors of $e^{1}\wedge e^{2}$.
Each of $e_{1}\wedge e_{3}$ and $e_{2}\wedge e_{4}$ applied to $e^{1}\wedge e^{2}$
yield $e^{3}\wedge e^{4}=\eta_{2}$, while $e_{1}\wedge e_{4}$ and
$e_{2}\wedge e_{3}$ give $e^{4}\wedge e^{3}=-\eta_{2}$. Each pair
occurs in both orders with the same coefficient, since $E_{ijkl}=E_{klij}$.
Including the minus sign in \eqref{eq:q-definition} and using the
first Bianchi identity gives 
\[
\langle Q_{2}(E)\eta_{1},\eta_{2}\rangle=-2(E_{1324}-E_{1423})=-2E_{1234}.
\]
Note that 
\[
\langle Q_{2}(E)\omega,\omega\rangle=\sum^{r}_{i=1}x^{2}_{i}\langle Q_{2}(E)\eta_{i},\eta_{i}\rangle+2\sum_{1\leq i<j\leq r}x_{i}x_{j}\langle Q_{2}(E)\eta_{i},\eta_{j}\rangle.
\]
In particular, the two terms involving $x_{1}x_{2}$ sum to $-4E_{1234}x_{1}x_{2}$.

The invariance of $E$ under $G$ also gives 
\begin{equation}
E_{1313}=E_{1414}=E_{2323}=E_{2424}.\label{eq:mixed-sectional-curvatures}
\end{equation}
To see this, consider a plane spanned by unit vectors $u=\cos\theta\,e_{1}+\sin\theta\,e_{2}$
and $v=\cos\phi\,e_{3}+\sin\phi\,e_{4}$. Let $h\in G$ rotate $P_{1}$
by $-\theta$ and $P_{2}$ by $-\phi$, and act as the identity on
$(P_{1}\oplus P_{2})^{\perp}$. Then $hu=e_{1}$ and $hv=e_{3}$.
Since the averaged tensor satisfies $h^{*}E=E$, we obtain 
\[
E(u,v,u,v)=(h^{*}E)(u,v,u,v)=E(hu,hv,hu,hv)=E_{1313}.
\]
Taking $u\in\{e_{1},e_{2}\}$ and $v\in\{e_{3},e_{4}\}$ gives \eqref{eq:mixed-sectional-curvatures}.

Let $h\in G$ be the rotation of $P_{2}$ that sends $e_{3}$ to $e_{4}$
and $e_{4}$ to $-e_{3}$, fixing $P^{\perp}_{2}$. Since $h^{*}E=E$,
we have $E_{1324}=-E_{1423}$. The first Bianchi identity then gives
\begin{equation}
E_{1234}=E_{1324}-E_{1423}=2E_{1324}.\label{eq:mixed-bianchi}
\end{equation}
Likewise, rotation by $\pi$ in either $P_{1}$ or $P_{2}$ shows
that a component with an odd number of indices in that plane vanishes.

Since $n\geq5$, we may choose a unit vector $e_{5}$ perpendicular
to both planes. Rotating either plane while fixing $e_{5}$ gives
$E_{1515}=E_{2525}$ and $E_{3535}=E_{4545}$. The condition $\Ric_{2}(E)\geq0$
gives 
\begin{equation}
\begin{aligned}2E_{1313} & =E_{1313}+E_{1414}\geq0,\\
2E_{1515} & =E_{1515}+E_{2525}\geq0,\\
2E_{3535} & =E_{3535}+E_{4545}\geq0,
\end{aligned}
\label{eq:coordinate-sectional-nonnegativity}
\end{equation}
and 
\begin{equation}
\begin{aligned}E_{1212}+E_{1313} & \geq0,\\
E_{3434}+E_{1313} & \geq0,\\
E_{1212}+E_{1515} & \geq0,\\
E_{3434}+E_{3535} & \geq0.
\end{aligned}
\label{eq:coordinate-two-term-sums}
\end{equation}

We claim that for every unit vector $e_{5}\in(P_{1}\oplus P_{2})^{\perp}$,
\begin{equation}
\begin{aligned}|E_{1234}| & \leq\frac{2}{3}\sqrt{(E_{1212}+E_{1515})(E_{3434}+E_{3535})}\\
 & \quad+\frac{2}{3}\sqrt{(E_{1313}+E_{1515})(E_{1313}+E_{3535})}.
\end{aligned}
\label{eq:ric-two-pair}
\end{equation}
To prove this, fix $s,t>0$ and take the unit vectors 
\[
u=\frac{se_{1}+e_{3}}{\sqrt{1+s^{2}}},\qquad v_{\pm}=\frac{te_{2}\pm e_{4}}{\sqrt{1+t^{2}}}.
\]
Applying $\Ric_{2}(E)\geq0$ to the orthonormal triples $(u,v_{\pm},e_{5})$
gives 
\[
E(u,v_{\pm},u,v_{\pm})+E(u,e_{5},u,e_{5})\geq0.
\]
Multiplying by $(1+s^{2})(1+t^{2})/(st)$ and expanding both signs
using \eqref{eq:mixed-sectional-curvatures} and \eqref{eq:mixed-bianchi},
we obtain 
\begin{align*}
3|E_{1234}| & \leq(E_{1212}+E_{1515})st+\frac{E_{3434}+E_{3535}}{st}\\
 & \quad+(E_{1313}+E_{1515})\frac{s}{t}+(E_{1313}+E_{3535})\frac{t}{s}.
\end{align*}
The product $st$ and the quotient $s/t$ range independently over
$(0,\infty)$. In each pair of terms the arithmetic-geometric mean
bound is attained when the two terms are equal, or approached in the
limit if a coefficient vanishes. Taking the two infima gives \eqref{eq:ric-two-pair}.

\subsection{Dimension five}

\begin{proposition}\label{prop:upper-two-five} Let $E$ be an algebraic
curvature tensor on $\R^{5}$ with $\Ric_{2}(E)\geq0$. Then 
\begin{equation}
Q_{2}(E)\leq\frac{13}{18}\Scal(E)\Id.\label{eq:two-form-five-estimate}
\end{equation}
The coefficient is optimal. \end{proposition}
\begin{proof}
Fix a unit two-form $\omega=x_{1}\eta_{1}+x_{2}\eta_{2}$ and average
$E$ as above. Interchanging $P_{1}$ and $P_{2}$ if necessary, we
may assume $E_{1515}\geq E_{3535}$. Summing the ten sectional curvatures
gives 
\[
\tfrac{1}{2}\Scal(E)=E_{1212}+E_{3434}+4E_{1313}+2E_{1515}+2E_{3535}.
\]
In the basis $(\eta_{1},\eta_{2})$, the quadratic form of $Q_{2}(E)$
has matrix 
\[
\begin{pmatrix}4E_{1313}+2E_{1515} & -2E_{1234}\\
-2E_{1234} & 4E_{1313}+2E_{3535}
\end{pmatrix}.
\]
Its larger eigenvalue gives 
\[
\langle Q_{2}(E)\omega,\omega\rangle\leq4E_{1313}+E_{1515}+E_{3535}+\sqrt{4E^{2}_{1234}+(E_{1515}-E_{3535})^{2}}.
\]

Apply the arithmetic-geometric mean inequality to the first term of
\eqref{eq:ric-two-pair}. The triangle inequality in $\R^{2}$ then
gives 
\[
\begin{aligned} & \sqrt{9E^{2}_{1234}+(E_{1515}-E_{3535})^{2}}\\
 & \quad\leq(E_{1212}+E_{1515})+(E_{3434}+E_{3535})\\
 & \qquad\quad{}+\sqrt{4(E_{1313}+E_{1515})(E_{1313}+E_{3535})+(E_{1515}-E_{3535})^{2}}\\
 & \quad=\tfrac{1}{2}\Scal(E)-2E_{1313},
\end{aligned}
\]
where the last square root equals $2E_{1313}+E_{1515}+E_{3535}$.
By \eqref{eq:coordinate-sectional-nonnegativity} and \eqref{eq:coordinate-two-term-sums},
the scalar curvature formula also gives 
\[
\tfrac{1}{2}\Scal(E)-2E_{1313}\geq2E_{1515}\geq2(E_{1515}-E_{3535}).
\]
Hence 
\begin{align*}
3\sqrt{4E^{2}_{1234}+(E_{1515}-E_{3535})^{2}} & \leq\sqrt{\bigl(\Scal(E)-4E_{1313}\bigr)^{2}+5(E_{1515}-E_{3535})^{2}}\\
 & \leq\Scal(E)-4E_{1313}+\tfrac{2}{3}(E_{1515}-E_{3535}),
\end{align*}
where the last inequality follows by squaring and applying the preceding
lower bound for $\Scal(E)-4E_{1313}$. Substituting in the eigenvalue
bound and collecting terms gives 
\begin{align*}
\tfrac{13}{2}\Scal(E)-9\langle Q_{2}(E)\omega,\omega\rangle & \geq3(E_{1212}+E_{1515})+4(E_{1212}+E_{1313})\\
 & \qquad+7(E_{3434}+E_{3535})\geq0
\end{align*}
by \eqref{eq:coordinate-two-term-sums}. This proves \eqref{eq:two-form-five-estimate}.

To see that the coefficient is optimal, consider the Fubini--Study
metric on $\mathbb{C}^{2}$ with holomorphic sectional curvature 4
and extend $T=R_{\mathrm{FS}}-I|_{\mathbb{C}^{2}}$ by zero to $\R^{5}$.
By Example~\ref{ex:projective-tensors}, $\Ric^{2}(T)=3$ and $\Scal(T)=12$.
Thus for $E=\frac{3}{2}I-T$ we have 
\[
\Ric_{2}(E)=3-\Ric^{2}(T)=0,\qquad\Scal(E)=30-12=18.
\]
Let $F$ be the Kähler form of $\mathbb{C}^{2}$. Since $F$ is parallel
for the Fubini--Study metric, $Q_{2}(R_{\mathrm{FS}})F=0$. By \eqref{eq:q-constant},
$Q_{2}(I|_{\mathbb{C}^{2}})F=4F$ and $Q_{2}(I)F=6F$ on $\R^{5}$.
Hence $Q_{2}(T)F=-4F$ and 
\[
Q_{2}(E)F=(9+4)F=\tfrac{13}{18}\Scal(E)F.
\]
\end{proof}

\begin{proposition}\label{prop:five-harmonic-pinching} Let $(M^{5},g)$
be a closed connected Riemannian manifold. 
\begin{enumerate}
\item If $\Ric^{2}(R)\leq\frac{1}{6}\Scal$ everywhere on $M$, then every
harmonic form is parallel. If the inequality is strict at one point,
then 
\[
b_{0}(M)=b_{5}(M)=1,\qquad b_{1}(M)=b_{2}(M)=b_{3}(M)=b_{4}(M)=0.
\]
\item If $\Ric^{2}(R)\leq\frac{13}{76}\Scal$ everywhere on $M$, then every
harmonic form of degree 2 or 3 is parallel. If the inequality is strict
at one point, then $b_{2}(M)=b_{3}(M)=0$. 
\end{enumerate}
\end{proposition}
\begin{proof}
For a unit vector $v$, average the three two-term Jacobi sums in
$v^{\perp}$ through each vector of an orthonormal basis of $v^{\perp}$.
Summing over the four basis vectors gives $\Scal(R|_{v^{\perp}})\leq6\Ric^{2}(R)$.
Hence 
\[
\Ric(R)(v,v)=\tfrac{1}{2}\bigl(\Scal-\Scal(R|_{v^{\perp}})\bigr)\geq\tfrac{1}{2}\bigl(\Scal-6\Ric^{2}(R)\bigr).
\]
For 2-forms, apply Proposition~\ref{prop:upper-two-five} to $E=\frac{1}{2}\Ric^{2}(R)I-R$,
which satisfies $\Ric_{2}(E)\geq0$. Since $\Scal(E)=10\Ric^{2}(R)-\Scal$
and $Q_{2}(I)=6\Id$, we obtain 
\[
Q_{2}(R)=3\Ric^{2}(R)\Id-Q_{2}(E)\geq\tfrac{1}{18}\bigl(13\Scal-76\Ric^{2}(R)\bigr)\Id.
\]
By \eqref{eq:q-hodge}, the same bounds hold in degrees 4 and 3, respectively.
Since $\Scal/10\leq\Ric^{2}(R)$ by frame averaging, the $\frac{1}{6}$
pinching implies $\Scal\geq0$ and hence the $\frac{13}{76}$ pinching.

In each of these degrees, \eqref{eq:bochner} shows that a harmonic
form is parallel under the corresponding bound. At a point of strict
inequality the curvature term is positive definite, so the form vanishes
there and hence everywhere. Harmonic functions are constant, and a
harmonic top-degree form is parallel since its Hodge dual is locally
constant. Finally, if $b_{1}(M)=\cdots=b_{4}(M)=0$, then $\chi(M)=0$
gives $b_{5}(M)=b_{0}(M)=1$. The coefficient $\frac{1}{6}$ is sharp
for simultaneous vanishing in degrees $1,2,3,4$, since $S^{1}\times S^{4}(1)$
has $\Ric^{2}=2$, $\Scal=12$, and $b_{1}=b_{4}=1$ by Example~\ref{ex:cylinder}. 
\end{proof}

\subsection{Dimensions six and higher}

Suppose $r=\lfloor n/2\rfloor\geq3$. In odd dimensions include the
extra 1-dimensional subspace $P_{r+1}$, so there are $m=\lceil n/2\rceil$
mutually orthogonal subspaces. Write $d_{i}=\dim P_{i}$ and choose
one unit vector $u_{i}\in P_{i}$. For distinct $i,j\in\{1,\ldots,m\}$,
rotation invariance makes $K_{ij}=E(u_{i},u_{j},u_{i},u_{j})$ independent
of these choices. We denote the sectional curvature of a two-plane
$P_{i}$ by $\sec_{E}(P_{i})$. By \eqref{eq:coordinate-sectional-nonnegativity}
and \eqref{eq:coordinate-two-term-sums}, 
\[
K_{ij}\geq0,\qquad K_{ij}+\sec_{E}(P_{i})\geq0\quad(i\leq r,\ j\ne i).
\]
Counting the $d_{i}d_{j}$ mixed coordinate planes for each pair gives
\[
\tfrac{1}{2}\Scal(E)=\sum^{r}_{i=1}\sec_{E}(P_{i})+\sum_{i<j}d_{i}d_{j}K_{ij}.
\]
The diagonal entry of $Q_{2}(E)$ at $\eta_{i}$ is $2\sum_{j\ne i}d_{j}K_{ij}$,
and for $1\leq i<j\leq r$ its entry at $\eta_{i},\eta_{j}$ is $-2\langle E\eta_{i},\eta_{j}\rangle$.

For $i<j\leq r$ and $k\ne i,j$, take $u_{k}$ as the fifth vector
in \eqref{eq:ric-two-pair}. Apply $2xy\sqrt{uv}\leq vx^{2}+uy^{2}$
to the first square root and retain the square term in the identity
$2xy\sqrt{uv}=vx^{2}+uy^{2}-(\sqrt{v}\,x-\sqrt{u}\,y)^{2}$ for the
second. With 
\[
D_{ij,k}=\sqrt{K_{ij}+K_{jk}}\,x_{i}-\sqrt{K_{ij}+K_{ik}}\,x_{j},
\]
this gives 
\begin{align*}
3|\langle E\eta_{i},\eta_{j}\rangle|x_{i}x_{j} & \leq\bigl(\sec_{E}(P_{j})+K_{ij}+2K_{jk}\bigr)x^{2}_{i}\\
 & \quad+\bigl(\sec_{E}(P_{i})+K_{ij}+2K_{ik}\bigr)x^{2}_{j}-D^{2}_{ij,k}.
\end{align*}
Put 
\[
B_{i}=\sec_{E}(P_{i})+\frac{m-3}{m-2}\sum_{\substack{j<k\\
j,k\ne i
}
}d_{j}d_{k}K_{jk}.
\]
Averaging over the $m-2$ choices of $k$ and summing over $i<j\leq r$
gives 
\begin{equation}
\tfrac{1}{2}\Scal(E)-\tfrac{3}{4}\langle Q_{2}(E)\omega,\omega\rangle\geq\sum^{r}_{i=1}B_{i}x^{2}_{i}+\frac{1}{m-2}\sum_{i<j\leq r}\sum_{k\ne i,j}D^{2}_{ij,k}.\label{eq:two-form-square-bound}
\end{equation}
Indeed, in the coefficient of $x^{2}_{i}$, a mixed curvature $K_{jk}$
with $j,k\ne i$ has multiplicity $d_{j}d_{k}$ in $\tfrac{1}{2}\Scal(E)$.
The pair bounds use $d_{j}d_{k}/(m-2)$ of this coefficient. The pairings
with $j$ and $k$ each contribute $2/(m-2)$ when both are 2-planes,
and only the pairing with the two-plane contributes when the other
is a line. The mixed terms involving $i$ cancel, except for the nonnegative
$\tfrac{1}{2}K_{im}x^{2}_{i}$ left over when $P_{m}$ is a line.

\begin{proposition}\label{prop:upper-two-six} Let $E$ be an algebraic
curvature tensor on $\R^{6}$ with $\Ric_{2}(E)\geq0$. Then 
\begin{equation}
Q_{2}(E)\leq\frac{20}{27}\Scal(E)\Id.\label{eq:two-form-six-estimate}
\end{equation}
The coefficient is optimal. If $E\ne0$, equality on a unit two-form
requires that its three singular values coincide. \end{proposition}
\begin{proof}
Here $m=r=3$, so $B_{i}=\sec_{E}(P_{i})$. Put $h_{i}=(-\sec_{E}(P_{i}))_{+}$
and order the planes so that $h_{1}\geq h_{2}\geq h_{3}$. The two
mixed curvatures involving $P_{1}$ are at least $h_{1}$, and the
third is at least $h_{2}$. The scalar curvature formula therefore
gives 
\[
\tfrac{1}{2}\Scal(E)\geq7h_{1}+3h_{2}-h_{3}.
\]

Write $s_{i}=\sum_{j\ne i}K_{ij}$. For each pair $i,j$ there is
a unique remaining index $k$, and $D_{ij,k}=\sqrt{s_{j}}\,x_{i}-\sqrt{s_{i}}\,x_{j}$.
Let $T$ be the sum of these three squares. Keeping the two pairs
containing $1$ and using $(u-v)^{2}\geq u^{2}/2-v^{2}$ gives 
\[
T\geq\tfrac{1}{2}(s_{2}+s_{3})x^{2}_{1}-s_{1}(x^{2}_{2}+x^{2}_{3})\geq s_{1}\bigl(\tfrac{3}{2}x^{2}_{1}-1\bigr).
\]
Here $s_{2}+s_{3}\geq s_{1}$. Since $T\geq0$ and $s_{1}\geq2h_{1}$,
it follows that $T\geq(h_{1}-h_{2})(x^{2}_{1}-\tfrac{2}{3})$. Thus
$\sum_{i}h_{i}x^{2}_{i}-T\leq h_{2}+\tfrac{2}{3}(h_{1}-h_{2})$. Substituting
in \eqref{eq:two-form-square-bound} yields 
\[
\tfrac{3}{4}\langle Q_{2}(E)\omega,\omega\rangle\leq\tfrac{1}{2}\Scal(E)+\tfrac{2h_{1}+h_{2}}{3}\leq\tfrac{5}{9}\Scal(E)-\tfrac{h_{1}-h_{3}}{9}.
\]
This proves \eqref{eq:two-form-six-estimate}. Equality requires $h_{1}=h_{2}=h_{3}$
and equality in the scalar curvature bound. Hence each $\sec_{E}(P_{i})=-h_{1}$
and each mixed curvature is $h_{1}$. If $E\ne0$, then $\Scal(E)>0$
by Section~\ref{sec:prelim}, so $h_{1}>0$. In this case \eqref{eq:two-form-square-bound}
forces $T=2h_{1}\sum_{i<j}(x_{i}-x_{j})^{2}=0$. Thus $x_{1}=x_{2}=x_{3}$.

For optimality take $E=\tfrac{5}{2}I-R_{\mathrm{FS}}$ on $\mathbb{C}^{3}$.
By Example~\ref{ex:projective-spaces}, $\Ric_{2}(E)=5-5=0$ and
$\Scal(E)=75-48=27$. Since the Kähler form $F$ is parallel, $Q_{2}(R_{\mathrm{FS}})F=0$,
so \eqref{eq:q-constant} gives $Q_{2}(E)F=20F$. 
\end{proof}

\begin{proposition}\label{prop:six-harmonic-pinching} Let $(M^{6},g)$
be a closed connected Riemannian manifold. 
\begin{enumerate}
\item If $\Ric^{2}(R)\leq\frac{1}{10}\Scal$ everywhere on $M$, then every
harmonic form is parallel. If the inequality is strict at one point,
then 
\[
b_{1}(M)=b_{2}(M)=b_{3}(M)=b_{4}(M)=b_{5}(M)=0.
\]
Here $b_{0}(M)=1$, and $b_{6}(M)=1$ if $M$ is orientable and 0
otherwise. 
\item If $\Ric^{2}(R)\leq\frac{5}{48}\Scal$ everywhere on $M$, then every
harmonic form of degree 2, 3, or 4 is parallel. If the inequality
is strict at one point, then $b_{2}(M)=b_{3}(M)=b_{4}(M)=0$. 
\end{enumerate}
Both coefficients are sharp for vanishing in their respective ranges.
\end{proposition}
\begin{proof}
For a unit vector $v$, averaging the two-term Jacobi sums in the
five-plane $v^{\perp}$ gives $\Scal(R|_{v^{\perp}})\leq10\Ric^{2}(R)$.
Thus 
\[
\Ric(R)(v,v)=\tfrac{1}{2}\bigl(\Scal-\Scal(R|_{v^{\perp}})\bigr)\geq\tfrac{1}{2}\bigl(\Scal-10\Ric^{2}(R)\bigr).
\]
By \eqref{eq:q-hodge} this also bounds $Q_{5}(R)$ from below.

Put $E=\frac{1}{2}\Ric^{2}(R)I-R$. Then $\Ric_{2}(E)\geq0$ and $\Scal(E)=15\Ric^{2}(R)-\Scal$.
Proposition~\ref{prop:upper-two-six} gives $Q_{2}(E)\leq\frac{20}{27}\Scal(E)\Id$,
and Theorem~\ref{thm:upper-flags} with $p=2$ and $j=3$ gives $Q_{3}(E)\leq\frac{5}{6}\Scal(E)\Id$.
Dividing by $j(6-j)$ gives the same coefficient $\frac{5}{54}$ in
both degrees. By \eqref{eq:q-constant} and Hodge duality, we obtain
for $j=2,3,4$ 
\[
\frac{Q_{j}(R)}{j(6-j)}=\tfrac{1}{2}\Ric^{2}(R)\Id-\frac{Q_{j}(E)}{j(6-j)}\geq\frac{5\Scal-48\Ric^{2}(R)}{54}\Id.
\]
Since $\Scal/15\leq\Ric^{2}(R)$ by frame averaging, the $\frac{1}{10}$
pinching implies $\Scal\geq0$ and hence the $\frac{5}{48}$ pinching.
In the indicated intermediate degrees, the Bochner identity \eqref{eq:bochner}
shows that every harmonic form is parallel. At a point of strict pinching
the corresponding curvature term is positive definite, so the form
vanishes there and hence everywhere. Harmonic functions are constant
and harmonic top-degree forms are locally constant multiples of the
volume form.

On $S^{1}\times S^{5}(1)$ we have $\Ric^{2}=2$, $\Scal=20$, and
$b_{1}=b_{5}=1$. For the Fubini--Study metric on $\CP^{3}$ we have
$\Ric^{2}=5$, $\Scal=48$, and $b_{2}=b_{4}=1$. These give sharpness
by Examples~\ref{ex:cylinder} and~\ref{ex:projective-spaces},
respectively. 
\end{proof}

\begin{proposition}\label{prop:upper-sharp-high-two} Let $n\geq7$
and let $E$ be an algebraic curvature tensor on $\R^{n}$ with $\Ric_{2}(E)\geq0$.
Then 
\[
Q_{2}(E)\leq\frac{2}{3}\Scal(E)\Id.
\]
Consequently every algebraic curvature tensor $R$ on $\R^{n}$ satisfies
\[
Q_{2}(R)\geq\frac{2}{3}\left(\Scal(R)-\frac{n^{2}-4n+6}{2}\Ric^{2}(R)\right)\Id.
\]
The coefficient $\frac{2}{n^{2}-4n+6}$ of $\Scal$ in the resulting
pinching condition for $Q_{2}(R)\geq0$ is optimal for algebraic curvature
tensors. \end{proposition}
\begin{proof}
If all $\sec_{E}(P_{i})\geq0$, the bound follows from \eqref{eq:two-form-square-bound}.
Otherwise choose $P_{1}$ with the smallest sectional curvature. By
homogeneity we may rescale $E$ so that $\sec_{E}(P_{1})=-1$. Then
$B_{1}\geq-1$ and $K_{1k}\geq1$ for every $k\ne1$.

Fix a two-plane $P_{j}$ with $j\ne1$. Since $n\geq7$, at least
two subspaces remain besides $P_{1},P_{j}$, and at least one is a
two-plane. In $B_{j}$ each of their mixed curvatures with $P_{1}$
has coefficient at least one, and a two-plane gives coefficient at
least two. Thus, for every $k\ne1,j$, these terms contribute at least
$K_{1k}+2$. Since $\sec_{E}(P_{j})\geq-1$, we have $B_{j}\geq1+K_{1k}$.

Dividing the defining identity for $D_{1j,k}$ by $\sqrt{K_{1j}+K_{jk}}\geq1$
and using $K_{1j}\geq1$ gives 
\[
x_{1}\leq|D_{1j,k}|+\sqrt{1+K_{1k}}\,x_{j}\leq|D_{1j,k}|+\sqrt{B_{j}}\,x_{j}.
\]
Squaring gives $\tfrac{1}{2}x^{2}_{1}\leq D^{2}_{1j,k}+B_{j}x^{2}_{j}$.
Average over $k$ and add the bounds for $j=2,3$. Their right sides
sum to at least $x^{2}_{1}\geq-B_{1}x^{2}_{1}$. All other terms on
the right of \eqref{eq:two-form-square-bound} are nonnegative once
$B_{1}x^{2}_{1}$ is accounted for. This proves $Q_{2}(E)\leq\tfrac{2}{3}\Scal(E)\Id$.

Apply the estimate to $E=\frac{1}{2}\Ric^{2}(R)I-R$ and use $Q_{2}(I)=2(n-2)\Id$.
This gives the asserted lower bound for $Q_{2}(R)$.

For sharpness, extend $E=4I|_{\mathbb{C}^{2}}-R_{\mathrm{FS}}$ by
zero to $\mathbb{R}^{n}$, taking holomorphic sectional curvature
four. Then $E$ has nonnegative sectional curvature, $\Scal(E)=24$,
and $Q_{2}(E)$ has eigenvalue $16=\tfrac{2}{3}\Scal(E)$ on the Kähler
form of $\mathbb{C}^{2}$. For $R=I-\tfrac{n-2}{8}E$, the same form
has eigenvalue 0 under $Q_{2}(R)$. Every plane through a normal direction
has $E$-curvature zero, so 
\[
\Ric^{2}(R)=2,\qquad\Scal(R)=n^{2}-4n+6.
\]
Subtracting a small positive multiple of $I$ from $R$ makes this
eigenvalue negative while the pinching ratio tends to $2/(n^{2}-4n+6)$
as the multiple tends to zero. 
\end{proof}

\begin{proposition}\label{prop:high-two-harmonic-pinching} Let $(M^{n},g)$
be a closed connected Riemannian manifold of dimension $n\geq7$.
If 
\[
\Ric^{2}(R)\leq\frac{2}{n^{2}-4n+6}\Scal
\]
everywhere on $M$, then every harmonic form of degree two or $n-2$
is parallel. If the inequality is strict at one point, then $b_{2}(M)=b_{n-2}(M)=0$.
\end{proposition}
\begin{proof}
Proposition~\ref{prop:upper-sharp-high-two} gives $Q_{2}(R)\geq0$,
with positive definiteness wherever the pinching is strict. By \eqref{eq:q-hodge},
the same holds for $Q_{n-2}(R)$. For a harmonic $j$-form $\omega$
in either degree, the Bochner identity \eqref{eq:bochner} implies
$\nabla\omega=0$ and $\langle Q_{j}(R)\omega,\omega\rangle=0$ everywhere.
At a point of strict pinching this forces $\omega=0$. Since $\omega$
is parallel and $M$ is connected, it vanishes identically. 
\end{proof}

\section{Curvature estimates in all degrees}

\label{sec:upper}

We combine the 2-form estimates of Section~\ref{sec:two-forms} with
the frame estimate in complementary degrees to prove Theorems~\ref{thm:upper-curvature-term}
and \ref{thm:second-prescribed-range}. For $3\leq j\leq n-3$, the
frame estimate applies in both degrees with $t_{j}=t_{n-j}=1$.

We first pass from degree $j-1$ on hyperplanes to degree $j$ on
the ambient space by counting coordinate subspaces in the frame identity
\eqref{eq:average}.

\begin{lemma}\label{lem:upper-contraction-hyperplanes} Let $E$
be an algebraic curvature tensor in dimension $n$ and $2\leq j\leq n-1$.
If $Q_{j-1}(E|_{H})\leq b\Scal(E|_{H})\Id$ on every hyperplane $H$,
then 
\[
\bigl((n+2)(j-2)+3\bigr)Q_{j}(E)\leq njb\Scal(E)\Id-(n-j+4b)\Ric(E)^{[j]}.
\]
If also $\Ric_{2}(E)\geq0$, $3\leq j\leq n-3$, and $b\geq0$, then
\[
Q_{j}(E)\leq\frac{nj(j+2)b}{(n+2)(j^{2}-1)+12b}\Scal(E)\Id.
\]
\end{lemma}
\begin{proof}
Fix an orthonormal frame $\mathcal{B}$. By Hodge duality on $e^{\perp}_{i}$,
\[
Q_{n-j}(E|_{e^{\perp}_{i}})\leq b\,\Scal(E|_{e^{\perp}_{i}})\Id\qquad\text{on }\Lambda^{n-j}(e^{\perp}_{i})^{*}.
\]
Extend both sides by zero as in \eqref{eq:average}. Each nonzero
summand of \eqref{eq:q-definition} on a coordinate $(n-j)$-form
makes two successive index replacements and uses $n-j+1$ or $n-j+2$
distinct indices. A term using $n-j+2$ indices occurs in $n-(n-j+2)=j-2$
coordinate hyperplanes, one for each unused index. A term using one
fewer index occurs once more and belongs to a unique coordinate $(n-j+1)$-plane.
Summing gives 
\[
\sum^{n}_{i=1}Q_{n-j}(E|_{e^{\perp}_{i}})=(j-2)Q_{n-j}(E)+B^{(n-j)}_{\mathcal{B}}(E).
\]

For a coordinate $j$-form $e^{i_{1}}\wedge\cdots\wedge e^{i_{j}}$,
its ambient Hodge dual receives the scalar contribution 
\[
\sum^{j}_{a=1}\Scal(E|_{e^{\perp}_{i_{a}}})=j\Scal(E)-2\sum^{j}_{a=1}\Ric(E)(e_{i_{a}},e_{i_{a}}).
\]
Thus the sum of the hyperplane inequalities, transported to $j$-forms,
is 
\[
(j-2)Q_{j}(E)+*^{-1}B^{(n-j)}_{\mathcal{B}}(E)*\leq b\bigl(j\Scal(E)\Id-2(\operatorname{diag}_{\mathcal{B}}\Ric(E))^{[j]}\bigr).
\]
By \eqref{eq:average}, \eqref{eq:diagonal-ricci-average}, and Hodge
duality, 
\begin{align*}
(n+2)*^{-1}\overline{B}_{n-j}(E)* & =3Q_{j}(E)+(n-j)\Ric(E)^{[j]},\\
(n+2)\int_{\mathrm{O}(n)}(\operatorname{diag}_{\mathcal{B}}\Ric(E))^{[j]}\,d\mathcal{B} & =2\Ric(E)^{[j]}+j\Scal(E)\Id.
\end{align*}
Averaging the preceding inequality therefore gives 
\[
\bigl((n+2)(j-2)+3\bigr)Q_{j}(E)+(n-j)\Ric(E)^{[j]}\leq b\bigl(nj\Scal(E)\Id-4\Ric(E)^{[j]}\bigr).
\]
This is the first assertion.

For the second, \eqref{eq:degree-frame-bound} in complementary degree
gives $\Ric(E)^{[j]}\geq\tfrac{3}{j+2}Q_{j}(E)$. Since $n-j+4b>0$,
substitution yields 
\[
\left((n+2)(j-2)+3+\frac{3(n-j+4b)}{j+2}\right)Q_{j}(E)\leq njb\Scal(E)\Id.
\]
Multiplying by $j+2$ gives the claimed bound, since 
\[
(j+2)\bigl((n+2)(j-2)+3\bigr)+3(n-j+4b)=(n+2)(j^{2}-1)+12b.
\]
\end{proof}

In the same degrees \eqref{eq:degree-frame-bound} gives $3Q_{j}(E)\leq(n-j+2)(\Scal(E)\Id-\Ric(E)^{[j]})$.
Divide by $n-j+2$ and add the complementary estimate divided by $j+2$.
We obtain 
\begin{equation}
Q_{j}(E)\leq\frac{(j+2)(n-j+2)}{3(n+4)}\Scal(E)\Id\quad\text{for }3\leq j\leq n-3.\label{eq:second-interior-frame}
\end{equation}

\begin{corollary}\label{cor:upper-two-range-high} Suppose $n\geq5$
and $\Ric_{2}(E)\geq0$. Then 
\[
Q_{j}(E)\leq\frac{j(n-j)(n-2)}{2(n^{2}-16)}\Scal(E)\Id\quad\text{for }2\leq j\leq n-2.
\]
\end{corollary}
\begin{proof}
By Hodge duality we may take $j\leq\frac{n}{2}$. In dimension 5 only
degree 2 remains. After division by $j(n-j)$, Proposition~\ref{prop:upper-two-five}
gives the coefficient $\frac{13}{108}<\frac{1}{6}$, as required.
In dimension 6, Proposition~\ref{prop:upper-two-six} in degree 2
and \eqref{eq:second-interior-frame} in degree 3 both give the normalized
coefficient $\frac{5}{54}<\frac{1}{10}$.

When $n=7$, only $j=2,3$ remain. Proposition~\ref{prop:upper-sharp-high-two}
and \eqref{eq:second-interior-frame} give 
\[
\frac{Q_{2}(E)}{2(7-2)}\leq\frac{1}{15}\Scal(E)\Id,\qquad\frac{Q_{3}(E)}{3(7-3)}\leq\frac{5}{66}\Scal(E)\Id.
\]
Since $\frac{1}{15}<\frac{5}{66}=\frac{7-2}{2(7^{2}-16)}$, this proves
the estimate in dimension 7.

Now suppose $n\geq8$. Every hyperplane has dimension at least 7 and
inherits $\Ric_{2}\geq0$. Proposition~\ref{prop:upper-sharp-high-two}
on the ambient space, and its application on the hyperplanes followed
by Lemma~\ref{lem:upper-contraction-hyperplanes} with $j=3$ and
$b=\frac{2}{3}$, give respectively 
\[
Q_{2}(E)\leq\frac{2}{3}\Scal(E)\Id\quad\text{and}\quad Q_{3}(E)\leq\frac{5n}{4(n+3)}\Scal(E)\Id.
\]
For $4\leq j\leq\frac{n}{2}$ the coefficient in \eqref{eq:second-interior-frame},
divided by $j(n-j)$, satisfies 
\[
\frac{1}{3(n+4)}\left(1+\frac{2(n+2)}{j(n-j)}\right)\leq\frac{1}{3(n+4)}\left(1+\frac{2(n+2)}{4(n-4)}\right)=\frac{n-2}{2(n^{2}-16)}.
\]
The normalized coefficients in degrees 2 and 3 satisfy 
\[
\frac{1}{3(n-2)}\leq\frac{n-2}{2(n^{2}-16)}\quad\text{and}\quad\frac{5n}{12(n^{2}-9)}\leq\frac{n-2}{2(n^{2}-16)}.
\]
Indeed, clearing denominators gives $(n-6)^{2}+8\geq0$ in the first
case and $(n-8)^{3}+12(n-8)^{2}+26(n-8)+60\geq0$ in the second. This
proves the estimate. 
\end{proof}

\begin{proposition}\label{prop:intermediate-harmonic-pinching} Let
$M^{n}$ be a closed connected Riemannian manifold of dimension $n\geq5$.
If the pointwise bound 
\begin{equation}
\Ric^{2}\leq\frac{2(n-2)}{n(n-1)(n-2)-2(n^{2}-16)}\Scal\label{eq:intermediate-harmonic-pinching}
\end{equation}
holds on $M$, then every harmonic $j$-form is parallel for $2\leq j\leq n-2$.
If the inequality is strict at one point, then $b_{j}(M)=0$ throughout
this range. For $n=8$ the coefficient $\frac{1}{20}$ is optimal
for nonnegativity of the curvature terms on algebraic curvature tensors.
\end{proposition}
\begin{proof}
At each point let $R$ be the curvature tensor and put $E=\tfrac{1}{2}\Ric^{2}(R)I-R$.
Each two-term Jacobi sum of $E$ is $\Ric^{2}(R)$ minus the corresponding
sum of $R$, so $\Ric_{2}(E)\geq0$. By linearity and \eqref{eq:q-constant},
\[
\Scal(E)=\tfrac{n(n-1)}{2}\Ric^{2}(R)-\Scal(R),\qquad Q_{j}(E)=\tfrac{j(n-j)}{2}\Ric^{2}(R)\Id-Q_{j}(R).
\]
Substituting in Corollary~\ref{cor:upper-two-range-high} gives 
\[
\frac{2(n^{2}-16)}{j(n-j)(n-2)}Q_{j}(R)\geq\left(\Scal(R)-\frac{n(n-1)(n-2)-2(n^{2}-16)}{2(n-2)}\Ric^{2}(R)\right)\Id.
\]
Since $n(n-1)(n-2)-2(n^{2}-16)=n^{2}(n-5)+2n+32>0$, \eqref{eq:intermediate-harmonic-pinching}
gives $Q_{j}(R)\geq0$, with positive definiteness wherever the pinching
is strict.

For a harmonic $j$-form $\omega$, the Bochner identity \eqref{eq:bochner}
gives 
\[
0=\int_{M}\bigl(|\nabla\omega|^{2}+\langle Q_{j}(R)\omega,\omega\rangle\bigr)\,dV.
\]
Both terms in the integrand are nonnegative, so $\nabla\omega=0$
and $\langle Q_{j}(R)\omega,\omega\rangle=0$ everywhere. At a point
of strict pinching the latter identity forces $\omega=0$. A parallel
form has constant norm on $M$, hence $\omega$ vanishes identically.
Hodge theory then gives $b_{j}(M)=0$.

For $n=8$, take $T=R_{\mathrm{FS}}-I$ on $\mathbb{C}^{4}$. Example~\ref{ex:projective-tensors}
gives $\Ric_{2}(T)=0$, $\Scal(T)=24$, and $Q_{4}(T)\Omega=24\Omega$
on a complex volume form $\Omega$. For $R=hI-T$ we therefore have
\[
\Ric^{2}(R)=2h,\quad\Scal(R)=56h-24,\quad Q_{4}(R)\Omega=(16h-24)\Omega.
\]
As $h$ increases to $\tfrac{3}{2}$ from below, the eigenvalue on
$\operatorname{Re}\Omega$ is negative and $\Ric^{2}(R)/\Scal(R)$
tends to $\tfrac{1}{20}$. Thus any larger coefficient admits an algebraic
curvature tensor with a negative eigenvalue in degree 4. 
\end{proof}

The coefficients in Theorem~\ref{thm:second-prescribed-range} are
\begin{equation}
A_{n,p}=\begin{cases}
\dfrac{13}{76}, & (n,p)=(5,2),\\[9pt]
\dfrac{5}{48}, & (n,p)=(6,2)\text{ or }(6,3),\\[9pt]
\dfrac{5}{72}, & (n,p)=(7,3),\\[9pt]
\dfrac{2}{n^{2}-4n+6}, & p=2,\ n\geq7,\\[9pt]
\dfrac{10n}{5n^{3}-17n^{2}+108}, & p=3,\ n\geq8,\\[9pt]
\dfrac{2(p+2)(n-p+2)}{n(n-1)(p+2)(n-p+2)-3(n+4)p(n-p)}, & 4\leq p\leq n/2.
\end{cases}\label{eq:second-degree-coefficients}
\end{equation}

\begin{proof}[Proof of Theorem~\ref{thm:second-prescribed-range}]
Propositions~\ref{prop:five-harmonic-pinching}, \ref{prop:six-harmonic-pinching},
and \ref{prop:high-two-harmonic-pinching} give the result for $p=2$.
Proposition~\ref{prop:six-harmonic-pinching} also covers $(n,p)=(6,3)$.
It remains to consider $n\geq7$ and $3\leq p\leq n/2$.

Set $E=\frac{1}{2}\Ric^{2}(R)I-R$, so $\Ric_{2}(E)\geq0$. Write
the estimate in degree $p$ as $Q_{p}(E)\leq a\,p(n-p)\Scal(E)\Id$.
Since $Q_{p}(I)=p(n-p)\Id$ and $\Scal(I)=n(n-1)$, we have 
\[
\frac{Q_{p}(R)}{p(n-p)}\geq\left(a\Scal(R)-\frac{n(n-1)a-1}{2}\Ric^{2}(R)\right)\Id.
\]
For $p=3$ and $n\geq8$, Proposition~\ref{prop:upper-sharp-high-two}
on each hyperplane allows us to apply Lemma~\ref{lem:upper-contraction-hyperplanes}
with $b=\frac{2}{3}$. It gives 
\[
Q_{3}(E)\leq\frac{5n}{4(n+3)}\Scal(E)\Id,\qquad a=\frac{5n}{12(n^{2}-9)}.
\]
For $p\geq4$ and for $(n,p)=(7,3)$, \eqref{eq:second-interior-frame}
gives 
\[
a=\frac{(p+2)(n-p+2)}{3(n+4)p(n-p)}.
\]
In particular, $a=\frac{5}{66}$ when $(n,p)=(7,3)$. Both estimates
give $a>\frac{1}{3(n+4)}>\frac{1}{n(n-1)}$. Substitution yields $A_{n,p}=\frac{2a}{n(n-1)a-1}$
with the values in \eqref{eq:second-degree-coefficients}. This expression
decreases as $a$ increases, so the largest normalized curvature coefficient
gives the smallest pinching coefficient. Thus $Q_{p}(R)\geq0$ under
the stated pinching, with positive definiteness wherever it is strict.
By \eqref{eq:q-hodge} the same holds for $Q_{n-p}(R)$, and the Bochner
identity \eqref{eq:bochner} gives parallelism and vanishing in both
degrees. 
\end{proof}

The coefficient $A_{6,2}=\frac{5}{48}$ in Theorem~\ref{thm:second-prescribed-range}
is sharp for vanishing in degrees 2 and 4. Indeed, for the Fubini--Study
metric on $\CP^{3}$ of Example~\ref{ex:projective-spaces}, $\Ric^{2}=5$,
$\Scal=48$, and $b_{2}=b_{4}=1$.

The constants in every even-dimensional middle degree are sharp for
nonnegativity of the corresponding algebraic curvature term. To see
this, let $n=2p$ with $p\geq3$ and set $T=R_{\mathrm{FS}}-I$ on
$\mathbb{C}^{p}$. Example~\ref{ex:projective-tensors} gives $\Ric_{2}(T)=0$,
$\Scal(T)=6p$, and $Q_{p}(T)\Omega=p(p+2)\Omega$ on a complex volume
form $\Omega$. For $R=hI-T$, it follows that 
\[
\Ric^{2}(R)=2h,\qquad\Scal(R)=2p(2p-1)h-6p,\qquad Q_{p}(R)\Omega=\bigl(p^{2}h-p(p+2)\bigr)\Omega.
\]
At $h=(p+2)/p$, the last eigenvalue is zero and 
\[
\frac{\Ric^{2}(R)}{\Scal(R)}=\frac{p+2}{2p(p^{2}-1)}=A_{2p,p}.
\]
Taking $h$ slightly smaller makes the eigenvalue on $\operatorname{Re}\Omega$
negative, with positive scalar curvature and pinching ratio tending
to $A_{2p,p}$ from above. This proves algebraic sharpness; it does
not assert sharpness for cohomology vanishing in every such degree.
\begin{proof}[Proof of Theorem~\ref{thm:upper-curvature-term}]
By \eqref{eq:q-hodge} we may take $j\leq\frac{n}{2}$. In degree
1, $\Scal(E|_{v^{\perp}})\geq0$ for each unit $v$ gives 
\[
Q_{1}(E)(v,v)=\frac{1}{2}\bigl(\Scal(E)-\Scal(E|_{v^{\perp}})\bigr)\leq\frac{1}{2}\Scal(E).
\]
For $j=2$, the coefficients $\frac{13}{18},\frac{20}{27},\frac{2}{3}$
in Propositions~\ref{prop:upper-two-five}, \ref{prop:upper-two-six},
and \ref{prop:upper-sharp-high-two} are strictly less than $\frac{n-2}{n-1}$
in the respective dimension ranges.

For $n\geq8$ and $j\geq3$, Corollary~\ref{cor:upper-two-range-high}
gives a normalized coefficient strictly below the required one, since
\[
\frac{n-2}{2(n^{2}-16)}<\frac{1}{2(n-1)}.
\]
It remains to check $j=3$ when $n=6,7$. The normalized coefficients
$\frac{5}{54}$ and $\frac{5}{66}$ from \eqref{eq:second-interior-frame}
are strictly less than $\frac{1}{10}$ and $\frac{1}{12}$, respectively.
Since $\Ric_{2}(E)\geq0$ and $E\ne0$ imply $\Scal(E)>0$, all these
comparisons are strict on every nonzero form. This proves \eqref{eq:upper-sharp-all-degrees}.
Finally, applying it to $\frac{1}{2}\Ric^{2}(R)I-R$ and using \eqref{eq:q-constant}
gives \eqref{eq:intro-upper-second}. 
\end{proof}

\section{Second intermediate Ricci pinching in dimensions at least five}

\label{sec:endpoints}
\begin{proof}[Proof of Theorem~\ref{thm:upper-homology}]
By \eqref{eq:intro-upper-second}, the pinching \eqref{eq:upper-pinching}
gives $Q_{j}(R)\geq0$ in all intermediate degrees, with positive
definiteness wherever the pinching is strict. The Bochner formula
\eqref{eq:bochner} shows that every harmonic form in these degrees
is parallel. At a point of strict pinching it must vanish, hence it
vanishes everywhere. In this case $M$ is a rational homology sphere
if it is orientable. The same holds in odd dimensions, since $\chi(M)=0$
then gives $b_{n}(M)=1$.

Suppose $g$ is nonflat. Set $h=\frac{1}{2}\Ric^{2}(R)$ and $E=hI-R$.
Pinching and averaging over frames give $(n-1)(n-2)h\leq\Scal(R)\leq n(n-1)h$,
so $h\geq0$. Choose a point with $R\ne0$. If $E\ne0$ there, the
strict inequality in Theorem~\ref{thm:upper-curvature-term} gives
$Q_{j}(R)>0$ for $2\leq j\leq n-2$. If $E=0$, then $R=hI$ with
$h>0$, and again $Q_{j}(R)>0$. Thus $b_{j}(M)=0$ in these degrees.

If $b_{1}+b_{n-1}>0$, pull back a nonzero harmonic form to the orientation
cover and use Hodge duality if necessary. The resulting parallel 1-form
splits off a line on the universal cover. If $\pi_{1}(M)$ is infinite,
translate the midpoints of arbitrarily long minimizing geodesics on
the universal cover into a fixed compact set. A subsequence converges
to a line. Since \eqref{eq:intro-upper-second} in degree 1 gives
$\Ric\geq0$, the Cheeger--Gromoll splitting theorem \cite{CGSplit}
applies.

Write the resulting product as $\mathbb{R}\times N^{n-1}$. Since
$\Scal_{N}=\Scal(R)$, the pinching gives 
\[
\Scal(E|_{TN})=(n-1)(n-2)h-\Scal_{N}\leq0.
\]
The restriction has nonnegative second intermediate Ricci curvature,
so its scalar curvature is also nonnegative. The trace argument in
Section~\ref{sec:prelim} now gives $E|_{TN}=0$. Every sectional
curvature of $N$ equals $h$ at the point in question. By Schur's
theorem and nonflatness, $h$ is a positive constant. Since $N$ is
complete and simply connected, it is the round sphere of this curvature.

Every isometry of the cylinder preserves the two factors. Proper discontinuity
of the deck action and compactness of the isometry group of the sphere
imply that the projection of the deck group to the isometries of the
line is discrete with finite kernel. The projected group acts cocompactly,
so the deck group is virtually cyclic. At a strict point the Ricci
tensor is positive definite, which excludes a line factor. In particular
strictness at one point forces $\pi_{1}(M)$ to be finite.

If $\pi_{1}(M)$ is finite, the universal cover is closed and orientable.
Any nonzero intermediate cohomology on this cover would give a line
factor by the argument above, contradicting compactness. Thus the
cover is a rational homology sphere. In even dimensions each orientation-preserving
deck transformation has Lefschetz number two, hence a fixed point.
A nonidentity deck transformation has no fixed points, so the orientation
character is injective. The deck group is trivial when $M$ is orientable
and has order two otherwise. 
\end{proof}

\section{The four-dimensional classification}

\label{sec:four-classification}
\begin{proof}[Proof of Theorem~\ref{thm:four-classification}]
Choose an orthonormal frame with $K_{12}=\max\sec$, where $K_{ij}=\sec(e_{i}\wedge e_{j})$.
For $i\in\{1,2\}$ and $j\in\{3,4\}$, the two planes defining $K_{12}$
and $K_{ij}$ share the direction $e_{i}$. Thus $K_{12}+K_{ij}\leq\Ric^{2}(R)$
and 
\[
4\Ric^{2}(R)\geq\sum^{2}_{i=1}\sum^{4}_{j=3}(K_{12}+K_{ij})=3K_{12}+\tfrac{1}{2}\Scal-K_{34}\geq2K_{12}+\tfrac{1}{2}\Scal.
\]
Under \eqref{eq:upper-four-ricci} this gives 
\[
\max\sec\leq2\Ric^{2}(R)-\tfrac{1}{4}\Scal\leq\left(\tfrac{5}{12}-\tfrac{1}{4}\right)\Scal=\tfrac{1}{6}\Scal,
\]
with strict inequality at each point where \eqref{eq:upper-four-ricci}
is strict.

Since $\Scal/12\leq\max\sec\leq\Scal/6$, we have $\Scal\geq0$, with
$\Scal>0$ at every nonflat point. For a unit vector $v$, add the
three two-term sectional curvature bounds in an orthonormal basis
of $v^{\perp}$. Each sectional curvature occurs twice, giving $\Scal(R|_{v^{\perp}})\leq3\Ric^{2}(R)$.
Hence 
\[
2\Ric(v,v)=\Scal-\Scal(R|_{v^{\perp}})\geq\Scal-3\Ric^{2}(R)\geq\tfrac{3}{8}\Scal.
\]
Thus $\Ric\geq0$ everywhere and $\Ric>0$ somewhere. An infinite
fundamental group would give a line on the universal cover and hence
a flat 1-dimensional factor by the Cheeger--Gromoll splitting theorem
\cite{CGSplit}, contradicting positivity at that point.

The universal cover is therefore closed and oriented. For every two-plane
$P$ its biorthogonal curvature satisfies 
\[
K^{\perp}(P)=\tfrac{1}{2}\bigl(K(P)+K(P^{\perp})\bigr)\leq\max\sec\leq\tfrac{1}{6}\Scal.
\]
By Cao and Li \cite[Theorem~1.3(2)]{CaoLiFour}, the simply connected
cover is diffeomorphic to $S^{4}$ or isometric to a multiple of the
Fubini--Study on $\CP^{2}$. In the projective case each deck transformation
acts on $H^{2}(\CP^{2};\mathbb{Z})$ by a sign $\varepsilon$. Its
Lefschetz number $1+\varepsilon+\varepsilon^{2}$ is nonzero, so the
covering is trivial.

In the spherical case the lifted metric has nonnegative isotropic
curvature by the same theorem. Since $S^{4}$ is simply connected
and $b_{2}(S^{4})=0$, the flat, surface product, and Kähler alternatives
in the theorem of Micallef and Wang \cite[Theorem~4.10]{MW} are excluded.
The Ricci flow therefore has positive isotropic curvature for small
positive time. By uniqueness the deck transformations remain isometries,
so this metric descends to $M$. Building on Hamilton's Ricci flow
with surgery \cite{HamiltonPIC}, Chen, Tang, and Zhu \cite{CTZPIC}
classified compact 4-manifolds with positive isotropic curvature.
Their classification gives $S^{4}$ or $\mathbb{RP}^{4}$ up to diffeomorphism
in our case. Indeed, finiteness of $\pi_{1}(M)$ excludes cylinder
summands and permits at most one $\mathbb{RP}^{4}$ summand.

On $\CP^{2}$ normalized by $\max\sec=4$, we have $\Ric^{2}=5$ and
$\Scal=24$ (Example~\ref{ex:projective-spaces}). Thus \eqref{eq:upper-four-ricci}
is an equality everywhere on the projective model, which proves the
strict case. 
\end{proof}

\ifdefined\XeTeXversion\else\microtypesetup{expansion=false}\fi 

\raggedright

\end{document}